\documentclass[a4paper,10pt]{article}
\usepackage[T1]{fontenc}
\usepackage{newtxtext}
\usepackage{amsmath,amsthm,mathtools}
\usepackage{newtxmath}
\usepackage[hmargin=19mm,vmargin=17.5mm,footskip=9mm]{geometry}

\usepackage{microtype}
\usepackage{titlesec}
\titlespacing*{\section}{0pt}{2.4ex plus .4ex minus .2ex}{1.25ex plus .2ex}
\titlespacing*{\subsection}{0pt}{2.1ex plus .4ex minus .2ex}{.9ex plus .2ex}
\usepackage[hidelinks]{hyperref}
\hypersetup{
  pdftitle={The optimal Nekhoroshev time exponent (n-1)/(2n(n-2)) at the classical radius},
  pdfauthor={Bingqi Yu and Yong Li},
  pdfsubject={Analytic quasi-convex Hamiltonian systems and Arnold diffusion},
  pdfkeywords={Nekhoroshev stability, optimal time exponent, Arnold diffusion, multiple scales}
}
\allowdisplaybreaks[2]
\numberwithin{equation}{section}
\newtheorem{theorem}{Theorem}[section]
\newtheorem{lemma}[theorem]{Lemma}
\newtheorem*{definition}{Definition}
\newcommand{\R}{\mathbb R}
\newcommand{\C}{\mathbb C}
\newcommand{\T}{\mathbb T}
\newcommand{\Z}{\mathbb Z}
\newcommand{\Id}{\mathrm{Id}}
\newcommand{\dd}{\mathrm{d}}
\newcommand{\diag}{\operatorname{diag}}
\newcommand{\dist}{\operatorname{dist}}
\newcommand{\ad}{\operatorname{ad}}
\newcommand{\arsinh}{\operatorname{arsinh}}
\newcommand{\sech}{\operatorname{sech}}
\newcommand{\Span}{\operatorname{span}}
\newcommand{\norm}[1]{\lVert #1\rVert}
\newcommand{\dif}{\Delta I}
\newcommand{\br}[2]{\{#1,#2\}_{L}}
\newcommand{\eps}{\varepsilon}
\newcommand{\bk}{b_*}
\newcommand{\doi}[2]{\href{https://doi.org/#1}{#2}}
\newcommand{\step}[1]{\par\smallskip\noindent\textit{#1.}\enspace}
\title{\vspace{-2.1em}\bfseries\boldmath The optimal Nekhoroshev time exponent
\(\displaystyle\frac{n-1}{2n(n-2)}\)\\[.3em]at the classical radius}
\author{Bingqi Yu\textsuperscript{1}\quad and\quad Yong Li\textsuperscript{1,2}\thanks{Corresponding author. E-mail addresses are
\href{mailto:yubq23@mails.jlu.edu.cn}{yubq23@mails.jlu.edu.cn} (B. Yu)
and \href{mailto:liyong@jlu.edu.cn}{liyong@jlu.edu.cn} (Y. Li).}\\[4pt]
\small\textsuperscript{1}School of Mathematics, Jilin University, Changchun 130012, P. R. China\\
\small\textsuperscript{2}Center for Mathematics and Interdisciplinary Sciences, Northeast Normal University, Changchun 130024, P. R. China}
\date{}
\begin{document}
\setlength{\abovedisplayskip}{3.7pt plus 1.5pt minus 1.7pt}
\setlength{\belowdisplayskip}{3.7pt plus 1.5pt minus 1.7pt}
\setlength{\abovedisplayshortskip}{2pt plus 1pt minus 1pt}
\setlength{\belowdisplayshortskip}{2.7pt plus 1pt minus 1pt}
\maketitle
\vspace{-2.7em}

\begin{abstract}
For analytic quasi-convex Hamiltonians, the classical Nekhoroshev
time exponent \(1/(2n)\) was long thought to be sharp
\cite[p.~295]{gcb2014}. For \(n\ge3\), we prove that the optimal
time exponent at the classical radius \(A\eps^{1/(2n)}\) is
\(\bk=(n-1)/(2n(n-2))\), where \(A>0\) is fixed and \(\eps\) bounds
the perturbation norm. Every orbit stays within this radius up to
time \(\exp(c_A\eps^{-\bk})\). Conversely, for the fixed kinetic energy
\(|I|^2/2\), we construct analytic potentials for which some orbit
exits by time \(\exp(C_A\eps^{-\bk})\) with \(|I(t)|\ge3/4\).
We also bound the drift of each action block in multiscale systems.
The exponent \(\bk\) is sharp for fixed curvature scales, though the
two bounds on the exit time can depend differently on these scales.
If one action has scale \(0<\delta\le1\) and the others have unit scale,
we prove stability up to time \(\delta^{-1/2}\exp[c_A(\delta^{p_n}/\eps)^{\bk}]\)
for \(\eps\le\eps_A\delta^{p_n}\), where \(p_n=2+1/(n-1)\) and
\(c_A,\eps_A\) are independent of \(\delta\).
\end{abstract}

\noindent\textbf{Keywords.} Nekhoroshev stability, quasi-convex Hamiltonians,
Arnold diffusion, multiple scales.\\
\textbf{MSC 2020.} 37J40, 37J25, 70H08.

\section{Introduction}\label{sec:intro}

How much can a small perturbation alter a planet's orbit over many
revolutions \cite{cdg2026}? In an integrable Hamiltonian system, the
action variables are constant. Under a small perturbation,
Kolmogorov--Arnold--Moser (KAM) theory \cite{arnold1963} describes
the motion on surviving invariant tori as a rotation with constant
frequencies. Nekhoroshev's theorem \cite{nek1977} bounds the drift
of the actions for exponentially long times along every orbit,
including those near resonances.

Let \(\eps\) bound the perturbation norm and write \(C\eps^\alpha\)
for the prescribed radius and \(\exp(c\eps^{-b})\) for the stability time.
For analytic quasi-convex Hamiltonians with \(n\) degrees of freedom,
Lochak and Neishtadt \cite{ln1992} and P\"oschel \cite[Theorem~1]{poschel}
obtained \(\alpha=b=1/(2n)\). The time exponent was conjectured to be
sharp \cite[pp.~295--296]{gcb2014}. As Marco and Sauzin
\cite[p.~208]{ms2002} observed, its optimality depends on the radius.

For \(0<\eps<1\), decreasing \(\alpha\) enlarges the radius
\(C\eps^\alpha\) and can extend the stability time \cite{bmm2022}.
Bounemoura and Marco \cite[Theorem~2.1]{bm2011} obtained
\(b=(1/2-\alpha)/(n-1)\) for \(0<\alpha\le1/(2n)\).
Zhang and Zhang \cite[Theorem~2.1]{zz2017} obtained
\(b=(1-8\alpha)/(2(n-2))\) for \(0<\alpha<1/(2n+4)\).
In both results, \(b>1/(2n)\) requires \(\alpha<1/(2n)\).

How large can \(b\) be at the classical radius \(A\eps^{1/(2n)}\)?
For \(n\ge3\) and any fixed \(A>0\), we prove that the optimal value is
\begin{equation}\label{eq:history}
 \bk=\frac{n-1}{2n(n-2)}=\frac1{2n}+\frac1{2n(n-2)} .
\end{equation}
The Zhang--Zhang exponent equals \(\bk\) at \(\alpha=1/(8n)\),
since \((1-1/n)/(2(n-2))=\bk\). The corresponding radius is
larger by a factor of order
\(\eps^{1/(8n)}/\eps^{1/(2n)}=\eps^{-3/(8n)}\).

Every orbit stays within \(A\eps^{1/(2n)}\) up to time
\(\exp(c_A\eps^{-\bk})\) (Theorem~\ref{thm:positive}). Adding an
analytic potential to \(|I|^2/2\), we construct an orbit that exits
by time \(\exp(C_A\eps^{-\bk})\) (Theorem~\ref{thm:negative}).

In a multiscale system, we ask how soon any action block can reach
its prescribed radius. For fixed curvature scales, the sharp time
exponent is again \(\bk\) (Theorem~\ref{thm:multi}). As the smallest
scale tends to zero, the two bounds on the logarithm of the exit time
can differ by an unbounded factor (see \eqref{eq:comparison}).

\subsection{The classical radius}\label{sec:classic}

Fix \(n\ge3\), a nonempty set \(P\subset\R^n\) and \(r,s>0\).
Write \(B_r(b)=\{z:|z-b|<r\}\) for a Euclidean ball and use the
induced matrix norm. With \(\T^n=\R^n/(2\pi\Z)^n\), set
\[
 P_r=\{z\in\C^n:\dist(z,P)<r\},\qquad
 \T_s^n=\{\theta\in\C^n/(2\pi\Z)^n:|\operatorname{Im}\theta|_\infty<s\}.
\]
Let \(I\) denote the actions and \(\theta\) the angles. We study
\begin{equation}\label{eq:model}
 H(I,\theta)=h(I)+F(I,\theta),\qquad
 F(I,\theta)=\sum_{k\in\Z^n}F_k(I)e^{ik\cdot\theta},
 \qquad (I,\theta)\in P_r\times\T_s^n .
\end{equation}
Integrating Hamilton's equations \(\dot I=-H_\theta,\ \dot\theta=H_I\) for
\(F=0\), we find \(I(t)=I(0)\) and \(\theta(t)=\theta(0)+t\omega(I(0))\),
where \(\omega=\nabla h\). A resonance means \(k\cdot\omega(I)=0\)
for some \(0\ne k\in\Z^n\). The functions \(h,F\) are holomorphic
and real on real arguments. We allow \(F\) to depend on \(\eps\) and assume
\begin{equation}\label{eq:norm}
 \norm{F}_{r,s}:=\sup_{z\in P_r}\sum_{k\in\Z^n}|F_k(z)|e^{s|k|_1}\le\eps,
 \qquad |k|_1=\sum_i |k_i|,\qquad \sup_{P_r}\norm{h''}\le M .
\end{equation}
For \(h''[v,v]=v^{\mathsf T}h''v\), we assume the following
quantitative quasi-convexity condition \cite[pp.~190--191]{poschel}.
There are \(\ell,m>0\) such that, for \(I\in P_r\cap\R^n,\ v\in\R^n\),
\begin{equation}\label{eq:qc}
 |\omega(I)\cdot v|\le\ell |v|\quad\Longrightarrow\quad
 h''(I)[v,v]\ge m|v|^2 .
\end{equation}
Thus the Hessian has a positive lower bound in directions nearly
orthogonal to \(\omega\), and in all directions when \(\omega=0\).
We write
\begin{equation}\label{eq:exponents}
 \dif(t)=I(t)-I(0),\qquad a=\frac{1}{2n},\qquad
 \bk=\frac{1/2-a}{n-2}.
\end{equation}

\begin{theorem}\label{thm:positive}
Fix \(A>0\). Under \eqref{eq:model}--\eqref{eq:qc}, the solution from each
\((I(0),\theta(0))\in P\times\T^n\) exists and satisfies
\begin{equation}\label{eq:classical}
 |\dif(t)|<A\eps^a
 \qquad\text{for}\qquad
 |t|\le\exp(c_A\eps^{-\bk}),\qquad 0<\eps\le\eps_A .
\end{equation}
The positive constants \(c_A,\eps_A\) depend only on
\(A,n,r,s,\ell,m,M\).
\end{theorem}

\begin{definition}
For fixed \(n,A\), the \emph{optimal time exponent at the classical
radius} is the largest \(b\) for which \eqref{eq:classical} holds with
\(b\) in place of \(\bk\) and the uniformity of Theorem~\ref{thm:positive}.
\end{definition}

As \(\alpha\downarrow0\), the Zhang--Zhang exponent tends to
\(1/[2(n-2)]\). Examples of Bessi \cite{bes1996,bes1997} and
Ke Zhang \cite{kzhang2011} attain this exponent for displacements
bounded below independently of \(\eps\) (see also \cite{lm2005,bf2021}).
For the smaller displacement \(A\eps^a\), we need a faster example.
Write \(e_i\) for the \(i\)-th coordinate vector.

\begin{theorem}\label{thm:negative}
Let \(h(I)=I^{\mathsf T}I/2\) and \(P=\overline B_{1/4}(e_{n-1})\).
For each \(A>0\) and all sufficiently small \(\eps>0\), there is a
real analytic potential \(F_\eps(\theta)\) with \(\norm{F_\eps}_{r,s}=\eps\)
such that \(h+F_\eps\) has an orbit satisfying
\begin{equation}\label{eq:escape}
 I([0,t_\eps])\subset P,\qquad
 |\dif(t_\eps)|>A\eps^a,\qquad
 0<t_\eps\le\exp(C_A\eps^{-\bk}) .
\end{equation}
Here \(C_A\) and the upper bound on \(\eps\) depend only on \(A,n,s\).
\end{theorem}

For these \(h,P\), write \(I_F(t;z)\) for the action at time \(t\)
from \(z\). Over real analytic potentials and initial points, set
\[
 T_A(\eps)=\inf_{\substack{F=F(\theta),\,\norm F_{r,s}\le\eps\\
 z\in P\times\T^n}}\inf\{t>0:|I_F(t;z)-I_F(0;z)|\ge A\eps^a\},
 \qquad \inf\varnothing=+\infty .
\]
By \eqref{eq:classical} and \eqref{eq:escape},
\(\exp(c_A\eps^{-\bk})\le T_A(\eps)\le t_\eps\le\exp(C_A\eps^{-\bk})\).
Taking logarithms, we obtain
\begin{equation}\label{eq:sharp}
 c_A\eps^{-\bk}\le\log T_A(\eps)\le C_A\eps^{-\bk}.
\end{equation}
A uniform estimate with \(b>\bk\) would imply
\(0<c\le\eps^b\log T_A(\eps)\le C_A\eps^{b-\bk}\to0\).
Along the orbit in \eqref{eq:escape},
\(|\omega(I)|=|I|\ge I_{n-1}\ge1-|I-e_{n-1}|\ge3/4\).

\subsection{Multiscale Hamiltonians}\label{sec:several}

A planet can complete many revolutions while its orbit changes
orientation only slightly. Such differences in time scales arise
in stability estimates \cite{guzzo1999} and KAM theory
\cite{hly2010,qian2019,zhao2023}. Other extensions concern the
geometry of \(h\) \cite{gcb2016,barbieri2025} and regularity
\cite{bmm2022,yuli2025}. Here we fix the analytic widths and ask how
the curvature in each group of actions affects its drift.

Write \(I=(I^{(1)},\ldots,I^{(N)})\), with \(I^{(j)}\in\R^{n_j}\)
and \(\sum_j n_j=n\). For the scale vector
\(\lambda=(\lambda_1,\ldots,\lambda_N)\), let
\[
 1=\lambda_1\ge\cdots\ge\lambda_N=\delta>0,\qquad
 D=\diag(\lambda_j\Id_{n_j})_{j=1}^N,\quad
 L=D^{1/2}=\diag(l_1,\ldots,l_n),\quad
 \Theta=\delta(\det D)^{n/(n-1)} .
\]
The \emph{curvature scale} of block \(j\) is \(\lambda_j\), that is,
the coefficient of \(|v^{(j)}|^2\) in \(|Lv|^2=\sum_i\lambda_i|v^{(i)}|^2\).
In \eqref{eq:model}, take \(h=h_\lambda\), \(F=F_{\lambda,\eps}\)
and impose the Hessian bounds
\begin{equation}\label{eq:weighted}
 \begin{gathered}
 \sup_{P_r}\norm{L^{-1}h_\lambda'' L^{-1}}\le M,\\
 |\nabla h_\lambda(I)\cdot v|\le\ell\sqrt\delta\,|Lv|
 \quad\Longrightarrow\quad h_\lambda''(I)[v,v]\ge m|Lv|^2
 \qquad(I\in P_r\cap\R^n,\ v\in\R^n).
 \end{gathered}
\end{equation}
The first bound allows coupling between blocks, since
\[
 |(h_\lambda'')_{ik}|
 =l_i l_k\,|e_i^{\mathsf T}L^{-1}h_\lambda''L^{-1}e_k|
 \le M l_i l_k .
\]
The second holds in particular if \(h_\lambda''\ge mD\) on real actions.
We require no upper or lower bound on the frequency norm.

\begin{theorem}\label{thm:multi}
Fix \(A>0\). Under \eqref{eq:model} and \eqref{eq:weighted}, there are
\(c_A,\eps_A>0\) such that, whenever
\(\norm F_{r,s}\le\eps\le\eps_A\Theta\) and \(\eps>0\),
the solution from each point of \(P\times\T^n\) exists and satisfies
\begin{equation}\label{eq:multi}
 |L\dif(t)|<A\sqrt\delta\,(\eps/\delta)^a
 \qquad\text{for}\qquad
 |t|\le\delta^{-1/2}\exp\!\left[c_A(\Theta/\eps)^{\bk}\right].
\end{equation}
The constants depend only on \(A,n,r,s,\ell,m,M\). In particular,
\begin{equation}\label{eq:blocks}
 |\Delta I^{(j)}(t)|<A\sqrt{\delta/\lambda_j}\,(\eps/\delta)^a
 \qquad(1\le j\le N).
\end{equation}

Conversely, for any such \(D\), permute coordinates so that
\(l_n=1\) and \(l_{n-2}^2=\delta\). Set
\[
 h_\lambda(I)=I^{\mathsf T}D I/2,\qquad P=\overline B_{1/4}(e_{n-1}),\qquad
 p_n=2+\frac1{n-1}.
\]
For \(0<\eps\le d_A\delta^{(2n-1)(n-1)}\), there is a real analytic
potential \(F_\eps(\theta)\) of norm \(\eps\) for which \(h_\lambda+F_\eps\)
has an orbit in \(P\) up to time \(t_\eps\) satisfying
\begin{equation}\label{eq:multiupper}
 |\Delta I_{n-2}(t_\eps)|>A(\eps/\delta)^a,\qquad
 0<t_\eps\le\exp\!\left[C_A(\delta^{p_n}/\eps)^{\bk}\right].
\end{equation}
Here \(C_A,d_A>0\) depend only on \(A,n,s\).
\end{theorem}

Since the largest and smallest weights are \(1,\delta\), we have
\[
 \delta^{n-1}\le\det D=\prod_j\lambda_j^{n_j}\le\delta,\qquad
 \delta^{(2n-1)(n-1)}\le\delta^{n+1}\le
 \Theta=\delta^{p_n}(\det D/\delta)^{n/(n-1)}\le\delta^{p_n}.
\]
Thus \(\eps\le\eps_A\delta^{n+1}\) suffices for \eqref{eq:multi} uniformly
in \(D\). For the quadratic example, take \(r=\ell=m=M=1\), \(d_A\le\eps_A\).
We compare the bounds for \(0<\eps\le d_A\delta^{(2n-1)(n-1)}\).

Let \(I_F\) now denote the actions of \(h_\lambda+F\). For \(F,z\) as
in \(T_A\), we take the first exit in any block and set
\[
 T_{A,D}(\eps)=\inf_{F,z}\inf\{t>0:
 \max_j\sqrt{\lambda_j}\,|I_F^{(j)}(t;z)-I_F^{(j)}(0;z)|
 \ge A\sqrt\delta\,(\eps/\delta)^a\}.
\]
By \eqref{eq:multiupper}, the maximum at \(t_\eps\) is at least
\(\sqrt\delta\,|\Delta I_{n-2}(t_\eps)|>A\sqrt\delta\,(\eps/\delta)^a\),
so \(T_{A,D}(\eps)\le t_\eps\). Using \eqref{eq:blocks} and
\(n\bk/(n-1)=1/[2(n-2)]\), we obtain
\begin{equation}\label{eq:comparison}
 \tfrac12\log(1/\delta)+c_A(\Theta/\eps)^{\bk}
 \le\log T_{A,D}(\eps)
 \le C_A(\delta^{p_n}/\eps)^{\bk}
 =C_A\left(\frac{\delta}{\det D}\right)^{1/[2(n-2)]}
       (\Theta/\eps)^{\bk}.
\end{equation}
For fixed \(D\), \(\log T_{A,D}(\eps)\asymp\eps^{-\bk}\) as \(\eps\downarrow0\).
Here \(X\asymp Y\) means \(cY\le X\le CY\), with positive constants that
may depend on \(D\). For one unit weight and \(n-1\) weights equal to
\(\delta\), the two bounds in \eqref{eq:comparison} differ by a factor
of order \(\delta^{-1/2}\) as \(\delta\downarrow0\). Indeed,
\[
 (\delta/\det D)^{1/[2(n-2)]}=\delta^{-1/2},\qquad
 (\Theta/\eps)^{\bk}\ge d_A^{-\bk}
 \delta^{[n+1-(2n-1)(n-1)]\bk}
 =d_A^{-\bk}\delta^{1-n},\qquad \delta^{n-1}\log(1/\delta)\to0 .
\]
If \(\det D\ge c\delta\) with \(c>0\) fixed, \eqref{eq:comparison} implies
\(\log T_{A,D}(\eps)\asymp(\delta^{p_n}/\eps)^{\bk}\) uniformly in this
range. With one weight \(\delta\) and all others equal to one,
\(\Theta=\delta^{p_n}\) and \eqref{eq:multi} holds throughout
\(0<\eps\le\eps_A\delta^{p_n}\).

\subsection{Proof strategy}

We prove Theorem~\ref{thm:multi}. When \(D=\Id\), we have
\(\delta=\Theta=1\), and Theorems~\ref{thm:positive} and \ref{thm:negative} follow.

\step{Step 1. Averaging}
In Section~\ref{sec:local}, the perturbation and radius become
\(\nu=\eps/\delta\) and \(R=A\nu^a\). For a subspace \(W\subset\R^n\),
modes with Fourier indices \(k\in W\) move the actions along \(Lk\).
Identity~\eqref{eq:cancellation} cancels the component of the initial
gradient orthogonal to \(LW=\{Lw:w\in W\}\).

\step{Step 2. Two small divisors}
For the rescaled integrable part \(g\), averaging a mode of index \(k\)
requires division by \(k\cdot L\nabla g\), which can be small near resonance. In
Section~\ref{sec:lower}, we increase the cutoff \(L_j\) as the radius
\(\rho_j\) shrinks, keeping \(L_j^2\rho_j\le C\sqrt\nu\).
Following \cite[Sections 3--4]{zz2017}, we show that an early exit
forces two such \emph{small divisors} at one time, measured by
\(k\cdot Lp,k'\cdot Lp\) for independent integer vectors \(k,k'\)
and the interpolated vector \(p\) in \eqref{eq:interpolate}.
We can add at most \(n-2\) independent vectors to \(Lk,Lk'\).
Each step costs a factor proportional to the final cutoff \(K\).
Thus \eqref{eq:area} and \eqref{eq:full} lead to
\[
 K^{n-2}\asymp\frac{(\det L)R}{\sqrt\nu},
 \qquad K\asymp(\Theta/\eps)^{\bk}.
\]

\step{Step 3. Escape}
In Section~\ref{sec:upper}, we couple a pendulum to \(n-1\) rotating angles.
We minimize an action integral over successive turns of the pendulum.
The resulting angular velocities follow a prescribed curve, producing
the displacement \(|\Delta I_{n-2}(t_\eps)|>A(\eps/\delta)^a\).

\section{Local stability}\label{sec:local}

We rescale the actions to obtain uniform curvature bounds from
\eqref{eq:weighted}. We then prove a stability estimate using the
frequency at one point, with constants independent of its magnitude.

\subsection{Normalization}

Fix \((I_0,\theta_0)\in P\times\T^n\). We rescale actions and time by
\begin{equation}\label{eq:coordinates}
 x=\delta^{-1/2}L(I-I_0),\qquad u=\sqrt\delta\,t,\qquad
 H^0(x,\theta)=\delta^{-1} H(I_0+\sqrt\delta L^{-1}x,\theta)
              =g(x)+f(x,\theta).
\end{equation}
Write \(I(x)=I_0+\sqrt\delta L^{-1}x\). Then \(g=h_\lambda(I(x))/\delta\),
\(f=F(I(x),\theta)/\delta\) and
\(|I(x)-I_0|\le\sqrt\delta\norm{L^{-1}}|x|=|x|\).
We use dots for derivatives with respect to \(u\). By the chain rule,
\[
 \dot x=\delta^{-1}L\,\frac{\dd I}{\dd t}=-LH^0_\theta,\qquad
 \dot\theta=\delta^{-1/2}H_I=LH^0_x.
\]
For a Hamiltonian \(Q\), the vector field \(X_Q=(-LQ_\theta,LQ_x)\)
acts on a function \(G\) by the Poisson bracket
\(
 \dot G=\br{G}{Q}:=G_\theta\cdot LQ_x-G_x\cdot LQ_\theta .
\)
Analyticity ensures local existence and uniqueness, and
\(\dot H^0=\br{H^0}{H^0}=0\).
Write \(\norm{\cdot}_{\rho,\sigma}\) for \eqref{eq:norm} on a ball
of radius \(\rho\) and an angle strip of width \(\sigma\).
Substituting \(v=L^{-1}w\) into \eqref{eq:weighted}, we obtain
\begin{equation}\label{eq:scaled}
 \begin{gathered}
 \nu=\eps/\delta,\quad \norm f_{r,s}\le\nu,\qquad
 \nabla g=\delta^{-1/2}L^{-1}\nabla h_\lambda,\qquad
 g''=L^{-1}h_\lambda''L^{-1},\quad \norm{g''}\le M,\\
 |\nabla g\cdot w|\le\ell |w|\quad\Longrightarrow\quad
 g''[w,w]\ge m|w|^2 .
 \end{gathered}
\end{equation}
Here \(\nabla h_\lambda\cdot v=\sqrt\delta\,\nabla g\cdot w\) and
\(|Lv|=|w|\). Our goal is \(|x|<A\nu^a\).

\step{Reduction to convexity}
To apply Taylor's formula in all directions, we make the integrable
part uniformly convex while preserving the orbit. Set \(E=H^0(0,\theta_0)\),
\(W_0=|\nabla g(0)|\) and \(M_0=8(M+2M^2/m+m)\). Take \(0<r'<r\) and \(\nu\) so small that
\[
 Mr'\le\ell/4,\qquad 4M_0r'/\ell\le1/4,\qquad 4M_0\nu/\ell^2\le1/4 .
\]
If \(W_0\le\ell/2\), then \(|\nabla g(x)|\le W_0+M r'\le3\ell/4\),
so \(g''\ge m\Id\) on the real ball by \eqref{eq:scaled}.
For \(W_0>\ell/2\), let
\[
 \gamma_0=M_0/W_0^2,\qquad \mathcal F(y)=y+\tfrac12\gamma_0(y-E)^2,\qquad
 \widetilde H=\mathcal F(H^0),\qquad \widetilde g=\mathcal F(g).
\]
This change preserves the time parametrization on the energy level \(H^0=E\), since
\[
 \br{H^0}{\widetilde H}=0,\qquad
 X_{\widetilde H}=(1+\gamma_0(H^0-E))X_{H^0}
                 =X_{H^0}\quad\text{on }H^0=E.
\]
On \(B_{r'}(0)\), the bound \(|\nabla g(x)-\nabla g(0)|\le Mr'\le W_0/2\)
implies
\[
 |g(x)-E|\le\int_0^1|\nabla g(tx)|\,|x|\,\dd t+\nu\le2W_0 r'+\nu,
 \qquad \gamma_0|g-E|\le4M_0r'/\ell+4M_0\nu/\ell^2\le1/2 .
\]
For products, we use the Fourier convolution estimate
\[
 \sum_k|(YZ)_k|e^{s|k|_1}
 \le\sum_{i,j}|Y_i|\,|Z_j|e^{s(|i|_1+|j|_1)}
 \quad\Longrightarrow\quad
 \norm{YZ}_{r',s}\le\norm Y_{r',s}\norm Z_{r',s}.
\]
Expanding the square and applying the chain rule, we obtain
\begin{align*}
 \widetilde H-\widetilde g
   &=(1+\gamma_0(g-E))f+\tfrac12\gamma_0 f^2,\qquad
 \norm{\widetilde H-\widetilde g}_{r',s}\le(3/2+\gamma_0\nu/2)\nu\le2\nu,\\
 \widetilde g''&=(1+\gamma_0(g-E))g''+\gamma_0\nabla g\nabla g^{\mathsf T},
 \qquad \norm{\widetilde g''}\le3M/2+4M_0 .
\end{align*}
At a real point, write \(e=\nabla g/|\nabla g|\) and
\(w=v+te\), \(v\perp e\). Since \(g''[v,v]\ge m|v|^2\),
\(\gamma_0|\nabla g|^2\ge M_0/4\) and
\(2M|v||t|\le m|v|^2/2+2M^2t^2/m\), we have
\begin{align*}
 g''[w,w]&\ge m|v|^2-2M|v||t|-Mt^2
 \ge\tfrac m2|v|^2-(M+2M^2/m)t^2,\\
 \widetilde g''[w,w]&\ge\tfrac m4|v|^2+
 \big[M_0/4-\tfrac32(M+2M^2/m)\big]t^2\ge\tfrac m4|w|^2.
\end{align*}
In this second case, replace \((\nu,A)\) by \((2\nu,2^{-a}A)\).
The target radius is unchanged since \(2^{-a}A(2\nu)^a=A\nu^a\).

\subsection{Local stability at one point}\label{sec:onepoint}

Write \(\Pi_U\) for orthogonal projection onto \(U\).
The mode \(Z_ke^{ik\cdot\theta}\) contributes \(-iLkZ_ke^{ik\cdot\theta}\)
to \(\dot x\). We retain modes with \(k\in W\), which move \(x\)
along \(LW\), and reduce the remaining terms to an exponentially small error.

\begin{lemma}\label{lem:local}
Fix \(\mu,\mathcal M,s>0\). There are constants
\(D_0>1\), \(B_0>1\), \(0<\zeta\le1\), \(c_0>0\),
\(0<C_0<D_0/2\) and \(K_0\ge1\) depending only on \(n,\mu,\mathcal M,s\)
with the following property. Let \(K\ge K_0\) be an integer,
\(0<d\le1/D_0\), and let \(g(x),f(x,\theta)\) be holomorphic on
\(B_{D_0d}(b)\times\T^n_{s/2}\), \(b\in\R^n\), real on real arguments, with
\[
 g''\ge\mu\Id\ \text{on real actions},\qquad
 \norm{g''}\le\mathcal M,\qquad
 \eta=\norm f_{D_0d,s/2}\le\zeta d^2.
\]
Suppose a subspace \(W\subset\R^n\) satisfies
\begin{equation}\label{eq:localtest}
 |\Pi_{LW}\nabla g(b)|\le2d,\qquad
 |k\cdot L\nabla g(b)|\ge B_0Kd
 \quad(k\in\Z^n\setminus W,\ 0<|k|_1\le K).
\end{equation}
Then every real orbit of \(g+f\) for \(\{\cdot,\cdot\}_L\) with \(x(0)=b\) satisfies
\[
 |x(u)-b|\le C_0d\qquad (|u|\le e^{c_0 K}).
\]
\end{lemma}

\begin{proof}
Put \(\rho=D_0d,\ \sigma=s/2\). To eliminate a mode \(k\), we will
divide its coefficient by \(i k\cdot L\nabla g\). For the indices
in \eqref{eq:localtest} and \(x\in B_\rho(b)\),
\[
 |k\cdot L\nabla g(x)|\ge B_0Kd-|Lk|\,\mathcal M|x-b|
 \ge B_0Kd-K\mathcal M\rho\ge\alpha:=B_0Kd/2
 \quad(B_0\ge2\mathcal M D_0).
\]
Here \(C\) may change from line to line and depends only on \(n,\mu,\mathcal M,s\).

\step{The bracket estimate}
On each smaller domain, use
\(
 |G|_*=\norm G+\sigma\norm{G_\theta}+\rho\norm{G_x},
\)
summing the component norms for vectors. A subscript \(-v\) means
that we decrease the radius by \(v\rho\) and the strip width by
\(v\sigma\). For \(0<v<1\) leaving both positive, we claim
\begin{equation}\label{eq:bracket}
 |\br{G}{Q}|_{*,-v}\le\frac{C}{v\rho\sigma}|G|_*|Q|_* .
\end{equation}
In fact, \(\norm{\br{G}{Q}}\le
\norm{G_\theta}\norm{Q_x}+\norm{G_x}\norm{Q_\theta}
\le 2|G|_*|Q|_*/(\rho\sigma)\).
For any function \(Y\), Cauchy's formula in one action coordinate and
the inequality \(\sup_{t\ge0}te^{-v\sigma t}=1/(ev\sigma)\) yield
\[
 \norm{Y_{x_i}}_{-v}\le\frac{\norm Y}{v\rho},
 \qquad \norm{Y_{\theta_i}}_{-v}\le\frac{\norm Y}{ev\sigma}.
\]
Indeed, for \(x\) in the reduced ball and \(s'\) the reduced angle width,
\[
 \sum_k|\partial_{x_i}Y_k(x)|e^{s'|k|_1}
 \le\frac{1}{2\pi v\rho}\int_0^{2\pi}
 \sum_k|Y_k(x+v\rho e^{it}e_i)|e^{s'|k|_1}\,\dd t
 \le\frac{\norm Y}{v\rho}.
\]
For each coordinate \(z\), let \(w_z=\rho\) for actions and
\(w_z=\sigma\) for angles. Apply these derivative bounds to \(w_zG_z\)
and \(w_zQ_z\). Since \(\norm{w_zG_z}\le|G|_*\), we have
\[
 \norm{(w_zG_z)_x}_{-v}\le\frac{n|G|_*}{v\rho},\qquad
 \norm{(w_zG_z)_\theta}_{-v}\le\frac{n|G|_*}{ev\sigma},\qquad
 w_z\partial_z\br GQ=\br{w_zG_z}Q+\br G{w_zQ_z}.
\]
The scalar bound on these two brackets, summed over \(z\), proves
\eqref{eq:bracket}.

\step{Removing Fourier modes}
Let \(N=\lfloor c_2K\rfloor\), where
\(0<c_2\le\min(1/2,\sigma/(4\log4))\). Write \(|\cdot|_j\) for
\(|\cdot|_*\) on widths \((3/4-j/(4N))(\rho,\sigma)\), also for noninteger \(j\).
Let \(P_K,P_W\) project onto \(|k|_1\le K\) and \(k\in W\), respectively.
Starting with \(Z_0=0,\ v_0=f\), we transform \(g+Z_j+v_j\) for
\(0\le j<N\). By Cauchy's estimates, \(|v_0|_0\le C_1\eta\).
Assume \(|v_j|_j\le C_1\eta\,2^{-j}\). To cancel the modes outside
\(W\) with \(|k|_1\le K\), we solve
\(\br g\chi=-(1-P_W)P_Kv_j\), the homological equation. Its solution is
\[
 \chi_k=\frac{(v_j)_k}{i k\cdot L\nabla g}
 \quad(0<|k|_1\le K,\ k\notin W),\qquad
 \chi_k=0\ \text{otherwise}.
\]
Indeed, \((\br g\chi)_k=-i(k\cdot L\nabla g)\chi_k\).
For each nonzero term, write \(a_k=(ik\cdot L\nabla g)^{-1}\).
On \(B_{3\rho/4}(b)\), Cauchy's formula on \(B_\rho(b)\) yields
\[
 |a_k|\le1/\alpha,\qquad |\partial_{x_i}a_k|\le4/(\alpha\rho),
 \qquad \partial_{x_i}\chi_k=a_k\partial_{x_i}(v_j)_k
       +(\partial_{x_i}a_k)(v_j)_k .
\]
Summing with the Fourier weights, we find \(|\chi|_j\le C|v_j|_j/\alpha\).
Put \(\ad_\chi^0G=G\), \(\ad_\chi G=\br{G}{\chi}\). For \(p\ge1\), divide the width loss
from \(j\) to \(j+1/2\) into \(p\) equal parts. Iterating
\eqref{eq:bracket} on these domains, we obtain
\begin{equation}\label{eq:lie}
 \frac{|\ad_\chi^p G|_{j+1/2}}{p!}
 \le\frac{1}{p!}\left(\frac{C p N|\chi|_j}{\rho\sigma}\right)^p|G|_j
 \le\xi_j^p|G|_j,\quad
 \xi_j=\frac{C' N|\chi|_j}{\rho\sigma}
 \le\frac{C''\eta K}{\alpha\rho}2^{-j}.
\end{equation}
Here \(p!\ge(p/e)^p\). Since
\(\eta K/(\alpha\rho)\le2\zeta/(B_0D_0)\),
choose \(\zeta\) small so that \(\xi_j\le2^{-j}/64\).
Reducing \(\zeta\) further, we ensure that
\[
 \sup\max\{|X_\chi^x|/\rho,|X_\chi^\theta|_\infty/\sigma\}
 \le C|\chi|_j/(\rho\sigma)\le 2^{-j}/(16N).
\]
For \(|t|\le1\), the displacement in units of \(\rho,\sigma\) is
at most \(1/(16N)\), less than the gap \(1/(8N)\) between domains
\(j+1\) and \(j+1/2\). Thus the flow \(\Phi_j^t\) of \(X_\chi\)
maps the former into the latter. It preserves real points since
\(\chi_{-k}=\overline{\chi_k}\) there. With
\(\mathcal J=\left(\begin{smallmatrix}0&-L\\ L&0\end{smallmatrix}\right)\),
the identity \(DX_\chi=\mathcal J\chi''\) implies
\[
 (DX_\chi)\mathcal J+\mathcal J(DX_\chi)^{\mathsf T}=0,\qquad
 D\Phi_j^t\,\mathcal J(D\Phi_j^t)^{\mathsf T}=\mathcal J .
\]
Both sides of the second identity solve \(\dot U=(DX_\chi)U+U(DX_\chi)^{\mathsf T}\)
with \(U(0)=\mathcal J\) along the flow. Thus \(\Psi=\Phi_j^t\) takes
orbits of \(Q\circ\Psi\) to orbits of \(Q\), since
\[
 D\Psi\,X_{Q\circ\Psi}
 =D\Psi\,\mathcal J(D\Psi)^{\mathsf T}(\nabla Q)\circ\Psi
 =X_Q\circ\Psi .
\]

For \(G=Z_j+v_j\) or \(G=\br g\chi\), we have
\(\frac{\dd^p}{\dd t^p}(G\circ\Phi_j^t)=(\ad_\chi^pG)\circ\Phi_j^t\).
For \(0\le t\le1\) on domain \(j+1\), Taylor's formula and \eqref{eq:lie} give
\[
 \left|G\circ\Phi_j^t-\sum_{a=0}^{p-1}\frac{t^a}{a!}\ad_\chi^aG\right|
 \le\int_0^t\frac{(t-u)^{p-1}}{(p-1)!}|\ad_\chi^pG|_{j+1/2}\,\dd u
 \le (t\xi_j)^p|G|_j\longrightarrow0 .
\]
Using \(g\circ\Phi_j^1-g=\int_0^1\br g\chi\circ\Phi_j^t\,\dd t\)
and \(\int_0^1t^p/p!\,\dd t=1/(p+1)!\), we obtain
\begin{align*}
 (g+Z_j+v_j)\circ\Phi_j^1&=g+Z_{j+1}+v_{j+1},\qquad
 Z_{j+1}=Z_j+P_WP_Kv_j,\\
 v_{j+1}&=(1-P_K)v_j+
 \sum_{p\ge1}\frac{\ad_\chi^p(Z_j+v_j)}{p!}
 +\sum_{p\ge1}\frac{\ad_\chi^p\br{g}{\chi}}{(p+1)!}.
\end{align*}
The series converge in \(|\cdot|_{j+1}\) by \eqref{eq:lie}.
For \(|k|_1>K\), the smaller width reduces each Fourier weight by a
factor \(e^{-|k|_1\sigma/(4N)}\le e^{-K\sigma/(4N)}\).
Since \(|\br g\chi|_j\le |v_j|_j\) and
\(|Z_j|_j\le\sum_{i<j}C_1\eta\,2^{-i}\le2C_1\eta\),
\begin{align*}
 |v_{j+1}|_{j+1}
 &\le e^{-K\sigma/(4N)}|v_j|_j+
 \frac{\xi_j}{1-\xi_j}(|Z_j|_j+2|v_j|_j)\\
 &\le C_1\eta\,2^{-j}(1/4+4/63)\le C_1\eta\,2^{-j-1}.
\end{align*}
This closes the induction. Put \(Z=Z_N,\ v=v_N\) and
\(\Phi=\Phi_0^1\circ\cdots\circ\Phi_{N-1}^1\).
For large \(K\), \(N\ge c_2K/2\) implies \(C_1 2^{-N}\le e^{-c_3K}\)
with \(c_3=c_2\log(2)/4\). On \(B_{\rho/2}(b)\times\T^n_{\sigma/2}\),
the transformed Hamiltonian has the normal form
\begin{equation}\label{eq:nf}
 \begin{gathered}
 (g+f)\circ\Phi=g+Z+v,\qquad P_W Z=Z,\qquad
 \norm Z\le C\eta,\quad \norm v\le\eta e^{-c_3 K},\\
 |\Phi^x-x|\le C\sum_{j<N}\eta 2^{-j}/\alpha
 \le C'\eta/\alpha\le\min(d,\rho/32).
 \end{gathered}
\end{equation}
Starting at \(x=b\), invert \(\Phi\) by running the flows for time
\(-1\) in order \(j=0,\ldots,N-1\). In either direction, a step
moves the action by at most \(\sup|L\chi_\theta|\le C|\chi|_j/\sigma\).
Thus \eqref{eq:nf} keeps the inverse steps within \(\rho/32\) of \(b\).

\step{Bounding the displacement}
Write \(Y\) for the transformed action, \(Y_0=Y(0)\) and
\(\xi=\Pi_{(LW)^\perp}\nabla g(Y_0)\).
From \(P_WZ=Z\), \eqref{eq:localtest} and \eqref{eq:nf},
\[
 LZ_\theta\in LW,\qquad
 |\nabla g(Y_0)-\xi|
 \le|\Pi_{LW}\nabla g(b)|+\mathcal M|Y_0-b|
 \le 2d+\mathcal M C'\eta/\alpha\le3d
\]
after decreasing \(\zeta\). The vector \(\xi\) itself can be large.
Differentiating along the transformed orbit and using \(\xi\perp LW\), we find
\begin{equation}\label{eq:cancellation}
 \begin{aligned}
 \frac{\dd}{\dd u}\big[\xi\cdot(Y-Y_0)+v\big]
  &=-\xi\cdot Lv_\theta+\br{v}{g+Z+v}\\
  &=v_\theta\cdot L(\nabla g(Y)-\xi)+\br vZ .
 \end{aligned}
\end{equation}
While \(|Y-Y_0|\le\rho/4\), the bound \(|Y-b|\le9\rho/32\) leaves
enough room to apply Cauchy's estimates. We have
\[
 |\nabla g(Y)-\xi|\le 3d+\mathcal M\rho/4,\qquad
 |v_\theta|+\rho|v_Y|\le C\eta e^{-c_3K},\quad
 |Z_\theta|+\rho|Z_Y|\le C\eta .
\]
Integrating \eqref{eq:cancellation} for \(|u|\le e^{c_3K/2}\) with
\(\rho\le1,\ \eta/\rho\le d/D_0\) yields
\[
 |\xi\cdot(Y-Y_0)|
 \le 2\eta e^{-c_3K}
 +C|u|\eta e^{-c_3K}(3d+\mathcal M\rho/4+\eta/\rho)\le C\eta .
\]
Conservation of \(g+Z+v\) now implies, with \(y=Y-Y_0\),
\begin{align*}
 \tfrac{\mu}{2}|y|^2
 &\le g(Y)-g(Y_0)-\nabla g(Y_0)\cdot y\\
 &\le 2(\norm Z+\norm v)+|\xi\cdot y|+3d|y|
 \le C\eta+\tfrac{\mu}{4}|y|^2+9d^2/\mu .
\end{align*}
Thus \(|y|^2\le(4C/\mu+36/\mu^2)d^2=:C_2^2d^2\).
Choose \(D_0>8(C_2+2)\), then \(B_0\ge2\mathcal M D_0\), then \(\zeta\)
as above. Since \(C_2d<\rho/4\), the solution cannot reach the boundary
\(|y|=\rho/4\) in this time. By \eqref{eq:nf},
\[
 |x(u)-b|\le |x(u)-Y(u)|+|Y(u)-Y_0|+|Y_0-b|
 \le (C_2+2)d\qquad (|u|\le e^{c_3K/2}).
\]
This proves the lemma with \(C_0=C_2+2,\ c_0=c_3/2\).
\end{proof}

\section{The stability bound}\label{sec:lower}

We argue by contradiction. If the action travels a distance \(R\) too
soon, Lemma~\ref{lem:local} will put both endpoints in the same open
ball of radius \(R/2\). Write the rescaled Hamiltonian as \(g_0+f_0\),
using the adjusted \(\nu,A\) when we apply \(\mathcal F\). By Section~2.1,
for \(\mu=m/8,\ \mathcal M=1+3M/2+4M_0\), we have \(g_0''\ge2\mu\Id\)
on real actions, \(\norm{g_0''}\le\mathcal M-1\) on the complex ball
and \(\norm{f_0}\le\nu\). Set
\begin{equation}\label{eq:cutoff}
 r_1=\sqrt\nu,\quad R=A\nu^a,\quad \Delta=\det L,\qquad
 K=\left\lfloor\kappa(\Delta R/r_1)^{1/(n-2)}\right\rfloor .
\end{equation}
For the original \(\nu=\eps/\delta\), the identities
\begin{equation}\label{eq:identity}
 \frac{\Delta R}{r_1}
 =A(\det D)^{1/2}(\delta/\eps)^{1/2-a}
 =A(\Theta/\eps)^{1/2-a},\qquad
 K^{n-2}r_1\le\kappa^{n-2}\Delta R
\end{equation}
follow from \(\frac n{n-1}(\frac12-a)=\frac12\).
The adjustment multiplies \(\Delta R/r_1\) by \(2^{-1/2}\).
In either case, \(\nu\le2\eps/\delta\le2\eps_A\), so
\[
 \Delta R/r_1\ge A(2\eps_A)^{a-1/2},\quad
 R\le A(2\eps_A)^a,\quad r_1/R\le (2\eps_A)^{1/2-a}/A .
\]
For fixed \(\kappa>0\), choosing \(\eps_A\) small makes \(K\) large and
\(R,r_1/R\) small uniformly in \(D\).
Suppose \(|x|\) first reaches \(R\) at some \(|u|\le e^{c_0 K}\).
Write \(\mathcal I=[u_-,u_+]\) for the interval between zero and this first exit.

\subsection{Successive averaging}\label{sec:averages}

As the balls shrink, we keep \(L_j^2\rho_j\le Cr_1\) for \eqref{eq:short}. Fix \(0<\gamma<1/128\), \(B>4(\mathcal M+B_0+1)\)
and \(c_s=\min(1,s)/8\). Set
\begin{equation}\label{eq:layers}
 \begin{aligned}
 \rho_j&=H_0r_1\,8^{-j},& \nu_j&=\nu\gamma^j,&
 L_j&=\min(K,\lceil Q(j+1)^3\rceil),\qquad J=\min\{j:L_j=K\},\\
 \sigma_0&=s,&
 \Delta_j&=\frac{c_s}{(j+1)^2},&
 \sigma_{j+1}&=\sigma_j-\Delta_j>3s/4 .
 \end{aligned}
\end{equation}
Indeed, \(\sum_{j\ge0}\Delta_j=c_s\pi^2/6<s/4\).
We will fix \(Q,H_0\ge1\) before taking \(\eps_A\) small enough that
\(K>Q+1\) and \(R+\rho_0<\min(1,r')/2\).
Below, \(C\) is independent of the scales and the orbit.

For fixed \(u\in\mathcal I\), denote by \(z_j=(x_j,\theta_j)\)
the point \(z_0=(x(u),\theta(u))\) after \(j\) changes of coordinates.
On \(B_{\rho_j}(x_j)\times\T^n_{\sigma_j}\), we maintain
\(\norm{f_j}_{\rho_j,\sigma_j}\le\nu_j,\ \norm{g_j''}\le\mathcal M\)
and \(g_j''\ge\mu\Id\) on real actions. Define
\[
 p_j=\nabla g_j(x_j),\qquad
 \mathcal D_j=\min_{0<|k|_1\le L_j}\frac{|k\cdot Lp_j|}{B L_j\rho_j}.
\]
If \(j<J\) and \(\mathcal D_j>1\), then for \(0<|k|_1\le L_j\),
\[
 |k\cdot L\nabla g_j(x)|\ge(B-\mathcal M)L_j\rho_j
 \ge BL_j\rho_j/2\qquad (x\in B_{\rho_j}(x_j)).
\]
Let \(P_j\) keep just these modes and put
\(\langle f_j\rangle=(f_j)_0=(2\pi)^{-n}\int_{\T^n} f_j\,\dd\theta\).
Define \((\chi_j)_k=(f_j)_k/(i k\cdot L\nabla g_j)\) for
\(0<|k|_1\le L_j\) and zero otherwise. Along its flow \(\Psi_j^t\),
\[
 \frac{\dd}{\dd t}(g_j\circ\Psi_j^t)=-(P_j f_j)\circ\Psi_j^t,\qquad
 \frac{\dd^2}{\dd t^2}(g_j\circ\Psi_j^t)=-\br{P_j f_j}{\chi_j}\circ\Psi_j^t .
\]
Applying Taylor's formula to \(g_j\) and integrating once for \(f_j\), we obtain
\begin{equation}\label{eq:onestep}
 \begin{aligned}
 z_{j+1}&=\Psi_j^{-1}(z_j),\qquad g_{j+1}=g_j+\langle f_j\rangle,\\
 f_{j+1}&=(g_j+f_j)\circ\Psi_j^1-g_{j+1}\\
 &=f_j-\langle f_j\rangle-P_j f_j
   +\int_0^1\br{f_j}{\chi_j}\circ\Psi_j^t\,\dd t
   -\int_0^1(1-t)\br{P_j f_j}{\chi_j}\circ\Psi_j^t\,\dd t .
 \end{aligned}
\end{equation}

On the domain of widths \(3\rho_j/4,\sigma_j-\Delta_j/4\), Cauchy's estimates give
\begin{equation}\label{eq:flowstep}
 \begin{gathered}
 \norm{\chi_j}\le\frac{C\nu_j}{L_j\rho_j},\qquad
 \norm{(\chi_j)_\theta}\le\frac{C\nu_j}{L_j\rho_j\Delta_j},\qquad
 \norm{(\chi_j)_x}\le\frac{C\nu_j}{L_j\rho_j^2},\\
 L_j\Delta_j\ge c_sQ(j+1)\quad(j<J),\qquad
 \nu_j/\rho_j^2=H_0^{-2}(64\gamma)^j .
 \end{gathered}
\end{equation}
On this domain, \eqref{eq:flowstep} implies
\[
 \frac{\sup|L(\chi_j)_\theta|}{\rho_j}+
 \frac{\sup|L(\chi_j)_x|_\infty}{\Delta_j}
 \le\frac{C\nu_j}{L_j\Delta_j\rho_j^2}
 \le\frac{C(64\gamma)^j}{c_sQ(j+1)H_0^2}\le\frac1{16}
\]
for large \(H_0\). Integrating to time \(-1\), we find
\(|x_{j+1}-x_j|\le\rho_j/16\).
From \(B_{\rho_{j+1}}(x_{j+1})\) with angle width \(\sigma_j-\Delta_j/2\),
the forward flow for \(0\le t\le1\) stays in the domain of
\eqref{eq:flowstep}, since \(|x(t)-x_j|\le\rho_j(1/16+1/8+1/16)=\rho_j/4\)
and \(|\operatorname{Im}\theta(t)|_\infty\le\sigma_j-7\Delta_j/16\).
On the starting domain, the sum of the terms with \(|k|_1>L_j\)
is bounded by \(\nu_j e^{-L_j\Delta_j/2}\).
For \(Y=f_j,P_j f_j\), the two integrands in \eqref{eq:onestep} satisfy
\[
 |\br{Y}{\chi_j}|\le
 C\left(\frac{\nu_j}{\Delta_j}\frac{\nu_j}{L_j\rho_j^2}
       +\frac{\nu_j}{\rho_j}\frac{\nu_j}{L_j\rho_j\Delta_j}\right).
\]
To recover the Fourier norm, put \(G=f_{j+1}\), \(\tau=\sigma_j-\Delta_j/2\)
and let \(M_j\) bound \(|G|\) on this starting domain.
Shift \(\theta\) to \(\theta-ib\,\operatorname{sgn}k\) coordinatewise,
where \(0<b<\tau\). Periodicity cancels the vertical sides of each contour, so
\[
 e^{b|k|_1}G_k(x)=(2\pi)^{-n}\int_{\T^n}
 G(x,\theta-ib\,\operatorname{sgn}k)e^{-ik\cdot\theta}\,\dd\theta,\qquad
 |G_k(x)|\le M_j e^{-b|k|_1}.
\]
Letting \(b\uparrow\tau\) and using \(\tau-\sigma_{j+1}=\Delta_j/2\), we find
\[
 \norm G_{\rho_{j+1},\sigma_{j+1}}
 \le M_j\sum_k e^{-|k|_1\Delta_j/2}
 =M_j\left(\frac{1+e^{-\Delta_j/2}}{1-e^{-\Delta_j/2}}\right)^n
 \le C M_j\Delta_j^{-n}.
\]
Take \(c'_s=c_s/2\). Substitution in \eqref{eq:onestep} yields
\begin{align}
 \frac{\norm{f_{j+1}}_{\rho_{j+1},\sigma_{j+1}}}{\nu_j}
 &\le C\Delta_j^{-n}\left(e^{-L_j\Delta_j/2}
        +\frac{H_0^{-2}(64\gamma)^j}{L_j\Delta_j}\right)\notag\\
 &\le C(j+1)^{2n}\left(e^{-c_s'Q(j+1)}+H_0^{-2}(64\gamma)^j\right)
 \le\gamma .\label{eq:iteration}
\end{align}
Choose \(Q\) so that \(2n\log m\le c_s'Qm/2\) for \(m\ge1\)
and \(Ce^{-c_s'Q/2}\le\gamma/2\). Since \(64\gamma<1/2\), we can then take
\(H_0\) so large that \mbox{\(CH_0^{-2}\sup_{j\ge0}(j+1)^{2n}(64\gamma)^j\le\gamma/2\)}.
On the next ball, Cauchy's estimate for \(g_{j+1}-g_j=\langle f_j\rangle\) yields
\begin{align}
 \norm{g_{j+1}''-g_j''}&\le C\nu_j/\rho_j^2,\qquad
 \sum_{j\ge0}\frac{C\nu_j}{\rho_j^2}=\frac{C}{H_0^2(1-64\gamma)}
 \le\min(\mu,1),\label{eq:curv}\\
 |p_{j+1}-p_j|+|x_{j+1}-x_j|
 &\le(1+\mathcal M)|x_{j+1}-x_j|+C\nu_j/\rho_j
 \le C\nu_j/\rho_j .\label{eq:increment}
\end{align}
By \eqref{eq:curv}, \(g_j''\ge(2\mu-\mu)\Id\) on real actions
and \(\norm{g_j''}\le\mathcal M-1+1\) on the complex ball.
In either direction, each step moves the action by at most
\(C\nu_j/(L_j\rho_j\Delta_j)\le C'\nu_j/\rho_j\).
Thus the total change of coordinates moves it by at most
\begin{equation}\label{eq:displacement}
 \sum_{j\ge0} C\nu_j/\rho_j=\frac{Cr_1}{H_0(1-8\gamma)} .
\end{equation}

\subsection{Interpolating the gradients}\label{sec:continuous}

The number of averaging steps may jump along \(\mathcal I\).
We interpolate the gradients to select a time at which to fix the coordinates.

Let \(\mathcal I_j=\{u\in\mathcal I:\mathcal D_i(u)>1\ (i<j)\}\).
We prove by induction that \(z_j,p_j,\mathcal D_j\) are continuous
on \(\mathcal I_j\). For \(j=0\), this follows from continuity of the orbit.
Near \(u_0\in\mathcal I_{j+1}\), the formulas for \(g_j,f_j\) agree
on overlaps, where the divisors are nonzero.
By \eqref{eq:flowstep}, the inverse flows lie in a common
compact subdomain \(\mathcal U\). In local angle coordinates,
Gronwall's inequality implies
\[
 C_*=\sup_{\mathcal U}\norm{DX_{\chi_j}}<\infty,\qquad
 |z_{j+1}(u)-z_{j+1}(u_0)|\le e^{C_*}|z_j(u)-z_j(u_0)|\to0 .
\]
Uniqueness of the flow in \eqref{eq:onestep} leads to the same \(g_{j+1},f_{j+1}\)
on the overlap. Hence \(p_{j+1}\) and the finite minimum
\(\mathcal D_{j+1}\) are continuous.
Put \(\psi(y)=\min(1,\max(0,y-1))\) and define
\begin{equation}\label{eq:interpolate}
 p(u)=p_0(u)+
 \sum_{j=0}^{J-1}\left(\prod_{i=0}^j\psi(\mathcal D_i(u))\right)
 (p_{j+1}(u)-p_j(u)).
\end{equation}
Set the \(j\)-th summand to zero outside \(\mathcal I_{j+1}\).
At a boundary point \(u_0\) of \(\mathcal I_{j+1}\), the first failed inequality
has \(\mathcal D_i(u_0)=1\) by continuity on \(\mathcal I_i\). Thus, as \(u\to u_0\)
inside \(\mathcal I_{j+1}\), \eqref{eq:increment} implies
\[
 \left|\left(\prod_{m=0}^j\psi(\mathcal D_m)\right)(p_{j+1}-p_j)\right|
 \le C\psi(\mathcal D_i)\nu_j/\rho_j\longrightarrow0 .
\]
Thus \(p\) is continuous. If \(\mathcal D_i\ge2\) for \(i<j\), the first \(j\)
weights equal one. By summing the terms from index \(i\) onwards,
we find that for each \(0\le i\le j\),
\begin{equation}\label{eq:closep}
 |p-p_i|\le\sum_{l\ge i}C\nu_l/\rho_l
 \le\frac{C\nu_i}{(1-8\gamma)\rho_i}
 \le\frac{\rho_i}{16D_0}
\end{equation}
since \(\nu_i/\rho_i^2\le H_0^{-2}\) and we take
\(16CD_0\le(1-8\gamma)H_0^2\).

For each \(u\in\mathcal I\), some \(j\le J\) satisfies \(\mathcal D_j(u)\le2\).
Otherwise, all steps up to \(J\) are defined, \(L_J=K\), and
Lemma~\ref{lem:local} applies to \(g_J+f_J\) with \(W=\{0\}\) and
\(d=\rho_J/D_0\), since
\[
 |k\cdot Lp_J|>2BK\rho_J\ge B_0Kd\quad(0<|k|_1\le K),
 \qquad \nu_J/d^2\le D_0^2/H_0^2\le\zeta .
\]
In these fixed coordinates, both endpoint actions would lie within
\(C_0d\) of \(x_J(u)\). Returning to the original coordinates by
\eqref{eq:displacement} would imply, for sufficiently small \(\eps_A\),
\[
 R=|x(u_+)-x(u_-)|\le 2C_0\rho_J/D_0+
 \frac{2Cr_1}{H_0(1-8\gamma)}\le C'r_1<R .
\]

Call \(0\ne k\in\Z^n\) \emph{primitive} if its entries have greatest
common divisor one. For such \(k\) with \(|k|_1\le K\) and first
nonzero entry positive, put
\[
 \mathcal A_k=\bigcup_{\substack{0\le j\le J\\ |k|_1\le L_j}}
 \{u\in\mathcal I:\mathcal D_i(u)\ge2\ (i<j),\
                         |k\cdot Lp_j(u)|\le 2B L_j\rho_j\}.
\]
Choose the first \(j\) with \(\mathcal D_j(u)\le2\) and a minimizing
vector \(m\). Divide by the greatest common divisor \(g\) of its entries,
choosing \(k=\pm m/g\) with the prescribed sign.
Then \(|k|_1\le L_j\) and \(|k\cdot Lp_j|=|m\cdot Lp_j|/g\le2B L_j\rho_j\).
Hence \(\mathcal I=\bigcup_k\mathcal A_k\). Each set is closed.
For a convergent sequence in a fixed term of the finite union, the
inequalities \(\mathcal D_i\ge2>1\) pass to the limit in order,
so \(p_j\) remains defined and the last inequality also persists.

For \(0\ne k\in\Z^n\), put \(h_k=\max(1,|Lk|)\) and
\(u_k(u)=|k\cdot Lp(u)|\). For \(u\in\mathcal A_k\) and the corresponding
\(j\), the bounds \(h_k\le |k|_1\le L_j\) and \eqref{eq:closep} yield
\begin{equation}\label{eq:short}
 \begin{aligned}
 u_k&\le |k\cdot Lp_j|+|Lk|\,|p-p_j|\le(2B+1)L_j\rho_j,\\
 h_k u_k+h_k^2\rho_j
 &\le (2B+2)L_j^2\rho_j
 \le (2B+2)H_0(Q+1)^2 r_1\sup_{i\ge0}(i+1)^6 8^{-i}
 =C_4 r_1 .
 \end{aligned}
\end{equation}
The term \(h_k u_k\) controls the projection in \eqref{eq:area},
while \(h_k^2\rho_j\) controls the radius in \eqref{eq:radius}.

\subsection{Two small divisors}\label{sec:two}

We first show that the direction of \(p\) must change. Take \(u_a\)
with \(|p(u_a)|=G:=\min_{\mathcal I}|p|\), and choose the endpoint
\(u_b\) for which \(x(u_b)\) is farthest from \(x(u_a)\).
Set \(x_a=x(u_a),\ x_b=x(u_b),\ y=x_b-x_a\).
The endpoints in action space are \(R\) apart, so \(R\le2|y|\le4R\).
Energy conservation leads to
\(|g_0(x_b)-g_0(x_a)|=|f_0(z_0(u_a))-f_0(z_0(u_b))|\le2\nu\).
Taylor's formula yields
\[
 g_0(x_b)-g_0(x_a)-\nabla g_0(x_a)\cdot y
 =\int_0^1(1-t)g_0''(x_a+ty)[y,y]\,\dd t\ge\mu|y|^2 .
\]
By exchanging \(a\) and \(b\), we have
\(\nabla g_0(x_b)\cdot y\ge g_0(x_b)-g_0(x_a)+\mu|y|^2\).
Since \(2\nu+Cr_1|y|\le \mu R^2/8\) for small \(\eps_A\),
\eqref{eq:closep} with \(i=0\) yields, for \(c_4=\mu/8\),
\begin{equation}\label{eq:chord}
 p(u_a)\cdot y\le 2\nu-\mu|y|^2+Cr_1|y|\le-c_4R^2,\qquad
 p(u_b)\cdot y\ge -2\nu+\mu|y|^2-Cr_1|y|\ge c_4R^2 .
\end{equation}
Thus \(G|y|\ge c_4R^2\) and \(G\ge c_4R/2\).
For \(\widehat p=p/|p|\), the opposite signs in \eqref{eq:chord} imply
\[
 |\widehat p(u_b)-\widehat p(u_a)|
 \ge\frac{(\widehat p(u_b)-\widehat p(u_a))\cdot y}{|y|}
 \ge\frac{c_4R^2}{|y|}\left(\frac1{|p(u_b)|}+\frac1G\right)
 \ge\frac{c_4R}{2G}.
\]
Choose \(v\) with \(|\widehat p_v(u_a)|\ge1/\sqrt n\) and
\(0<c_5<c_4/(4\sqrt n)\). Let \(E_0\) run from \(u_a\) towards \(u_b\)
up to the first \(u_c\) with \(|\widehat p(u_c)-\widehat p(u_a)|=c_5R/G\).
On \(E_0\), \(|\widehat p_v|\ge1/\sqrt n-c_5 R/G\ge1/(2\sqrt n)\).
Set \(\beta=\widehat p/\widehat p_v\). On the hyperplane \(\beta_v=1\),
we compare the two directions using the map
\(\mathcal N(\beta)=\beta/|\beta|\). We have
\[
 \norm{D\mathcal N(\beta)}=\frac{\norm{\Id-\mathcal N(\beta)\mathcal N(\beta)^{\mathsf T}}}{|\beta|}\le1,
 \qquad
 \frac{c_5R}{G}\le |\beta(u_c)-\beta(u_a)|
 \le\sqrt{n-1}\max_{i\ne v}|\beta_i(u_c)-\beta_i(u_a)|.
\]
Here \(\mathcal N(\beta)=\pm\widehat p\) with a fixed sign, and the line segment
between the two values of \(\beta\) lies in \(\beta_v=1\).
Thus some \(\beta_i\) takes every value in an interval of length
\(c_6R/G\), where \(c_6=c_5/\sqrt{n-1}\).

Let \(q\) be the least power of two with \(q\ge 8G/(c_6 R l_i)\).
Since \(G/R\ge c_4/2\), \(q\ge2\). The range of \(q l_i \beta_i/l_v\)
contains an interval of length \(q l_i c_6R/(l_v G)\ge 8\).
Choose distinct odd integers \(a_1,a_2\) in it and times \(u_j\in E_0\)
with \(q l_i\widehat p_i(u_j)=a_j l_v\widehat p_v(u_j)\).
As \(|\beta_i|\le2\sqrt n\), we have
\begin{equation}\label{eq:ratio}
 \begin{gathered}
 k^{(j)}=q e_i-a_j e_v,\quad \gcd(q,a_j)=1,\quad
 k^{(j)}\cdot Lp(u_j)=0,\qquad |a_j|l_v\le2\sqrt n\, ql_i,\qquad j=1,2,\\
 h_{k^{(j)}}\le T:=(1+2\sqrt n)ql_i,\qquad
 \frac{8G}{c_6 R}\le ql_i<\frac{16G}{c_6 R}.
 \end{gathered}
\end{equation}
The factor \(l_v\) in \(|Lk^{(j)}|\) cancels the denominator in
\(a_j=q l_i \beta_i(u_j)/l_v\). We have found two exact relations at
different times. We need two small scalar products at the same time.

\begin{lemma}\label{lem:two}
There are linearly independent vectors \(k,k'\in\Z^n\) and a time
\(u_*\in E_0\cap\mathcal A_k\) such that
\begin{equation}\label{eq:tworelations}
 h_{k'}\le3T h_k,\qquad u_{k'}(u_*)\le 2C_4 r_1/h_k .
\end{equation}
If \(q>K\), one may take \(k'=k^{(1)}\).
\end{lemma}

\begin{proof}
For \(q>K\), take \(u_*=u_1,\ k'=k^{(1)}\) and choose \(k\) with
\(u_1\in\mathcal A_k\). If \(k=\tau k'\), then \(\tau q,\tau a_1\in\Z\).
Since \(\gcd(q,a_1)=1\), we have \(\tau\in\tau(q\Z+a_1\Z)\subset\Z\),
contradicting \(|k|_1\le K<q\). Thus \eqref{eq:tworelations} follows from \eqref{eq:ratio}.

Suppose next that \(q\le K\) and \eqref{eq:tworelations} never holds.
If \(u_j\in\mathcal A_k\), then \(k\) must be parallel to \(k^{(j)}\),
since \(u_{k^{(j)}}(u_j)=0\) and \(h_{k^{(j)}}\le T\).
Both vectors are primitive, so \(k=\pm k^{(j)}\). The two times
therefore correspond to distinct indices with \(h_k\le T\).

Start with \(E=E_0,\ S=T\). We construct successively smaller
closed intervals \(E\) meeting at least two sets \(\mathcal A_k\)
with \(h_k\le S\). After the first step, we also require \(h_k>S/3\)
for every \(\mathcal A_k\) meeting \(E\).
The nonempty sets \(E\cap\mathcal A_k\) with \(h_k\le S\) are pairwise disjoint.
Otherwise, ordering the two indices at an intersection by \(h_k\le h_{k'}\),
we would have
\[
 u_{k'}\le C_4r_1/h_{k'}\le C_4 r_1/h_k,\qquad
 h_{k'}\le T\ \text{initially},\qquad
 h_{k'}\le S<3h_k\ \text{thereafter}.
\]
Our sign convention makes distinct primitive indices independent.
The two inequalities would therefore imply \eqref{eq:tworelations}.

Choose \(a'\in E\cap\mathcal A_k\) and \(b'\in E\cap\mathcal A_w\)
that minimize the distance between distinct sets in this finite
family of compact sets. Order them so that \(a'<b'\). Then
\[
 (a',b')\cap\bigcup_{h_m\le S}\mathcal A_m=\varnothing,\qquad
 \max(h_w/h_k,h_k/h_w)\le\max(T,3)\le3T .
\]
An intermediate point in the union would be closer to an endpoint
in a different set. At the endpoints, the failure of \eqref{eq:tworelations},
together with \eqref{eq:short}, yields
\[
 u_w(a')>2C_4r_1/h_k\ge2u_k(a'),\qquad
 u_k(b')>2C_4r_1/h_w\ge2u_w(b').
\]
For \(j=1,2\), the continuous function \(u_k-ju_w\) is negative
at \(a'\) and positive at \(b'\). At a zero \(s_j\in(a',b')\), we can
therefore choose \(\tau_j=\pm1\) so that
\[
 m_j=k+\tau_j j w,\quad m_j\cdot Lp(s_j)=0,\quad
 h_{m_j}\le h_k+jh_w\le3S,\qquad
 \det\begin{pmatrix}1&\tau_1\\1&2\tau_2\end{pmatrix}
 =2\tau_2-\tau_1\ne0 .
\]
Thus \(m_1,m_2\) are independent. If \(s_j\in\mathcal A_{k''}\),
then \(h_{k''}>S\) and \(h_{m_j}\le3S<3Th_{k''}\).
Thus \(m_j\) must be parallel to \(k''\). As \(k''\) is primitive,
\(m_j=r k''\) for \(0\ne r\in\Z\), and \(S<h_{k''}\le h_{m_j}\le3S\).
No index can be parallel to both \(m_1,m_2\), so \(s_1\ne s_2\).
The closed interval between them satisfies both requirements with
\(3S\) in place of \(S\). After finitely many steps, \(S=3^mT\ge K\).
Then \((a',b')\subset\bigcup_{h_k\le K}\mathcal A_k\) contradicts the gap.
\end{proof}

\subsection{Volumes and projections}\label{sec:volumes}

At the time \(u_*\) of Lemma~\ref{lem:two}, put \(p=p(u_*)\)
and choose \(j\) as in \eqref{eq:short}. For independent integer
columns, let \(\mathsf K_l=(k,k',k_3,\ldots,k_l)\),
\(W_l=\operatorname{range}\mathsf K_l\), \(U_l=LW_l\).
The squared volume spanned by the columns of \(L\mathsf K_l\) is
\(v_l^2=\det(\mathsf K_l^{\mathsf T}L^2\mathsf K_l)\).
For a set \(S\) of \(l\) rows, write \(\mathsf K_l[S]\) for the
corresponding square submatrix. By the Cauchy--Binet formula,
\begin{equation}\label{eq:minors}
 v_l^2=\sum_{|S|=l}\left(\prod_{i\in S}l_i^2\right)\det(\mathsf K_l[S])^2
 \ge\Delta^2 .
\end{equation}
Indeed, \(|\det(\mathsf K_l[S])|\ge1\) for some \(S\), and
\(\prod_{i\in S}l_i^2\ge\prod_{i=1}^n l_i^2=\Delta^2\).
In an orthonormal basis of \(U_2\), let \(Lk=(x_1,x_2)\),
\(Lk'=(y_1,y_2)\) and \(z=\Pi_{U_2}p\). Then
\[
 \begin{pmatrix}x_1&x_2\\ y_1&y_2\end{pmatrix} z
 =\binom{k\cdot Lp}{k'\cdot Lp},\qquad
 (x_1 y_2-x_2 y_1)z
 =\binom{y_2}{-y_1}(k\cdot Lp)+\binom{-x_2}{x_1}(k'\cdot Lp).
\]
Taking norms and using \(|x_1y_2-x_2y_1|=v_2\) together with
\eqref{eq:short} and \eqref{eq:tworelations}, we obtain
\begin{equation}\label{eq:area}
 \begin{aligned}
 v_2|\Pi_{U_2}p|&\le |Lk'|u_k+|Lk|u_{k'}
 \le 3T h_k u_k+2C_4r_1\le 5 C_4 T r_1,\\
 v_2\rho_j&\le |Lk'||Lk|\rho_j\le3T h_k^2\rho_j\le3C_4 T r_1 .
 \end{aligned}
\end{equation}

We enlarge the plane until the remaining divisors satisfy
\eqref{eq:localtest}. Put \(B_1=5C_4+1,\ B_2=B_0+4\) and
\(b_l=B_1Tr_1(B_2K)^{l-2}\).
Starting with \(k,k'\), choose a longest independent list with
\(|k_i|_1\le K\) for \(i\ge3\) and \(v_l|\Pi_{U_l}p|\le b_l\).
The pair satisfies this by \eqref{eq:area}. Since \(T\le CG/R\),
\begin{equation}\label{eq:full}
 \frac{b_n}{\Delta G}
 \le C B_1 B_2^{n-2}\frac{K^{n-2} r_1}{\Delta R}
 \le C B_1 B_2^{n-2}\kappa^{n-2}<\frac1{4\sqrt n}
\end{equation}
for sufficiently small \(\kappa\). A list of length \(n\) would imply
\(b_n\ge v_n|p|\ge\Delta G\) by \eqref{eq:minors}. Hence \(l<n\).
Write \(W=W_l,\ U=U_l,\ d=b_l/v_l\).
For \(z\in\Z^n\setminus W\) with \(|z|_1\le K\), put
\(z'=\Pi_{U^\perp}Lz\ne0\).
Subtracting the projection of \(Lz\) onto \(U\) leaves the volume
unchanged. The remaining column \(z'\) is orthogonal to \(U\), so
\[
 v_{l+1}=v_l|z'|,\qquad
 \Pi_{U+\R Lz}p=\Pi_U p+\frac{z'\cdot p}{|z'|^2}z',\qquad
 |z'\cdot p|\le |z\cdot Lp|+K|\Pi_U p|.
\]
The extended list violates the defining bound for \(l+1\), so
\begin{align*}
 b_{l+1}&<v_l|z'|\,|\Pi_{U+\R Lz}p|
 \le v_l\big(|z'|\,|\Pi_U p|+|z'\cdot p|\big)\\
 &\le v_l\big(2K|\Pi_U p|+|z\cdot Lp|\big)
 \le 2Kb_l+v_l|z\cdot Lp|.
\end{align*}
By substituting \(b_{l+1}=B_2Kb_l\) and \(d=b_l/v_l\), we have
\begin{equation}\label{eq:space}
 |\Pi_{LW}p|\le d,\qquad
 |z\cdot Lp|>(B_2-2)K d .
\end{equation}
Each column added after the first two satisfies \(|Lz|\le|z|_1\le K\).
Hence \(v_l\le v_2K^{l-2}\). By substituting the expression for \(b_l\) into \(d=b_l/v_l\)
and using \eqref{eq:area}, \eqref{eq:identity} and \(l\le n-1\), we get
\begin{equation}\label{eq:radius}
 \rho_j\le\frac{B_1 T r_1}{v_2}\le d
 \le\frac{C T K^{n-3} r_1}{v_l}
 \le C\kappa^{n-2}\frac{T\Delta}{K v_l} R .
\end{equation}

If \(q\le K\), then \(T\le C K\) and \(v_l\ge\Delta\).
If \(q>K\), the second column is \(k'=q e_i-a_1 e_v\).
By \eqref{eq:full},
\[
 |\Pi_U p|\le b_n/\Delta<G/(4\sqrt n)<|p\cdot e_v|.
\]
Thus \(e_v\notin U\). As \(Le_v=l_ve_v\), also \(e_v\notin W\).
If \(x=\alpha e_i+\tau e_v\in W\), then
\(x-(\alpha/q)k'=(\tau+\alpha a_1/q)e_v\in W\), so \(x\in\R k'\).
Let \(\mathsf M\) contain the other \(l-1\) columns, and remove rows
\(i,v\) to obtain \(\mathsf M_0\). By independence,
\(\mathsf M_0y=0\Rightarrow\mathsf M y\in W\cap\Span(e_i,e_v)=\R k'
\Rightarrow y=0\). Choose \(l-1\) remaining rows \(S\) with
\(\det\mathsf M[S]\ne0\). Expansion along the column \(k'\) leads to
\[
 |\det\mathsf K_l[S\cup\{i\}]|
 =\left|\det\begin{pmatrix}q&\mathsf M[\{i\}]\\0&\mathsf M[S]\end{pmatrix}\right|
 =q|\det \mathsf M[S]|\ge q .
\]
By \eqref{eq:minors}, \(v_l\ge q\Delta\), so
\(T\Delta/(K v_l)\le(1+2\sqrt n)l_i/K\) even when \(q>K\).
In both cases, we conclude from \eqref{eq:radius} that \(d\le C\kappa^{n-2}R\).
We choose \(\kappa\) small enough that \(2C_0d\le R/2\) and then
\(\eps_A\) small enough that \(R+D_0d<\min(1,r')\).
To fit the ball required in Lemma~\ref{lem:local}, choose
\(i'=\max\{i\le j:\rho_i\ge D_0d\}\) if \(D_0d\le\rho_0\).
As \(d\ge\rho_j\), we have \(i'<j\) and
\(\rho_{i'}=8\rho_{i'+1}<8D_0d\).
Otherwise, take \(i'=0\) and use \(B_{D_0d}(x_0)\subset B_{r'}(0)\).
In either case, \eqref{eq:closep} yields
\[
 |p_{i'}-p|\le\frac{\rho_{i'}}{16D_0}\le d,\qquad
 \nu_{i'}\le H_0^{-2}\rho_{i'}^2\le64D_0^2H_0^{-2}d^2\le\zeta d^2 .
\]
The last condition on \(H_0\) is imposed before fixing \(C_4,B_1,\kappa\).
By \eqref{eq:space}, the gradient \(p_{i'}=\nabla g_{i'}(x_{i'})\) satisfies
\eqref{eq:localtest}, since
\[
 |\Pi_{LW}p_{i'}|\le2d,\qquad
 |z\cdot Lp_{i'}|\ge |z\cdot Lp|-K d\ge B_0Kd .
\]
We now fix these coordinates at \(u_*\) and apply Lemma~\ref{lem:local}
in both time directions. For \(\Psi=\Psi_0^1\circ\cdots\circ\Psi_{i'-1}^1\)
(the identity if \(i'=0\)), the flow identity of Section~\ref{sec:onepoint} leads to
\[
 (g_0+f_0)\circ\Psi=g_{i'}+f_{i'},\qquad
 D\Psi\,X_{g_{i'}+f_{i'}}=X_{g_0+f_0}\circ\Psi,\qquad
 \Psi(z_{i'}(u_*))=z_0(u_*).
\]
Uniqueness identifies the image with the original orbit.
At either endpoint \(u\) of \(\mathcal I\), \eqref{eq:displacement}
bounds the change of coordinates, so
\[
 |x(u)-x_{i'}(u_*)|\le C_0d+\frac{Cr_1}{H_0(1-8\gamma)},\qquad
 R\le 2C_0d+\frac{2Cr_1}{H_0(1-8\gamma)}\le R/2+ C'r_1/H_0<R .
\]
This rules out a first exit. The closed ball \(\overline B_R(0)\)
times \(\T^n\) is compact in the domain, so the solution extends
throughout the interval. By \eqref{eq:cutoff}--\eqref{eq:identity},
\[
 c_0K\ge\frac{c_0\kappa}{2}(\Delta R/r_1)^{1/(n-2)}
 \ge c_A(\Theta/\eps)^{(1/2-a)/(n-2)}
 =c_A(\Theta/\eps)^{\bk}.
\]
Finally, \(t=u/\sqrt\delta\) and
\(\sqrt{\lambda_j}|\Delta I^{(j)}|\le|L\dif|=\sqrt\delta\,|x|
<A\sqrt\delta\,(\eps/\delta)^a\) prove \eqref{eq:multi}--\eqref{eq:blocks}
with the original \(A\).

\section{An upper bound for the exit time}\label{sec:upper}

Following Bessi \cite{bes1996,bes1997} and Ke Zhang \cite{kzhang2011},
we couple a pendulum to \(n-1\) rotators, whose angles have constant
velocities without the coupling. We prescribe a sequence of velocities
and minimize the action over successive turns of the pendulum.
We show that the resulting orbit crosses the radius for the block of
weight \(\delta\), proving \eqref{eq:multiupper} and, for \(D=\Id\), \eqref{eq:escape}.

\subsection{Choosing the velocities}

In this section, \(d=n-1\), \(I=(J,y)\) and \(\theta=(\vartheta,q)\).
Here \(q\) is the pendulum angle and \(\vartheta\in\T^d\) is the vector of rotator angles.
With \(l_n=1,\ l_{d-1}^2=\delta\), set
\[
 B_-=\diag(l_1^{-2},\ldots,l_{d-1}^{-2}),\qquad
 B=\diag(B_-,l_d^{-2}),\qquad D=\diag(B^{-1},1).
\]
For positive definite \(B\), write
\(\langle v,w\rangle_B=v^{\mathsf T}Bw\), \(|v|_B^2=\langle v,v\rangle_B\).
Here \(c,C\) depend only on \(n,s\), and \(C_A\) also on \(A\). Set
\begin{equation}\label{eq:parameters}
 \begin{gathered}
 X=\frac{\delta^{p_n}}{\eps},
 \qquad
 K=\left\lceil(4A\sqrt{2(1+e^s)})^{1/(d-1)} X^{\bk}\right\rceil,\\
 \eta=e^{-B_1 K},\qquad \rho^2=\frac{\eps}{(1+e^s)(1+\eta)},\qquad
 V=l_d/\rho.
 \end{gathered}
\end{equation}
We choose \(B_1>0\) below, independently of \(\delta,\eps\). Set
\begin{equation}\label{eq:potential}
 \begin{aligned}
 W(q)&=1-\cos q,\qquad
 c_k=\frac{e^{-(s+1)|k|_1}}{\sum_{j\in\Z^d\setminus\{0\}}e^{-|j|_1}},
 \qquad U(\vartheta)=-\sum_{k\in\Z^d\setminus\{0\}}c_k\cos(k\cdot\vartheta),\\
 H&=\tfrac12(J^{\mathsf T}B^{-1}J+y^2)
       -\rho^2 W(q)(1+\eta U(\vartheta)).
 \end{aligned}
\end{equation}
The perturbation is \(F=-\rho^2 W(1+\eta U)\). Since \(c_{-k}=c_k\),
the Fourier coefficients satisfy \(U_0=0,\ U_k=-c_k\) for \(k\ne0\).
Since \(W\) and \(U\) depend on disjoint sets of variables,
\[
 \norm F_{r,s}=\rho^2\left(1+2\cdot\tfrac12 e^s\right)
 \left(1+\eta\sum_{k\ne0}c_k e^{s|k|_1}\right)
 =\rho^2(1+e^s)(1+\eta)=\eps .
\]
Since \(L^{-1}h_\lambda''L^{-1}=L^{-1}DL^{-1}=\Id\) and
\(h_\lambda''[v,v]=|Lv|^2\), \eqref{eq:weighted} holds with \(m=M=1\).
In physical time,
\[
 \frac{\dd\vartheta}{\dd t}=B^{-1}J,\quad
 \frac{\dd q}{\dd t}=y,\quad
 \frac{\dd J}{\dd t}=\rho^2\eta W\nabla U,\quad
 \frac{\dd y}{\dd t}=\rho^2(1+\eta U)\sin q .
\]
We use \(u=\rho t\), dots for \(\dd/\dd u\) and the rescaled Lagrangian
\(\mathcal L=(J\cdot\dd\vartheta/\dd t+y\,\dd q/\dd t-H)/\rho^2\).
Hamilton's system then implies
\begin{equation}\label{eq:lagrangian}
 \begin{aligned}
 J&=\rho B\dot\vartheta,\qquad y=\rho\dot q,\qquad
 B\ddot\vartheta=\eta W(q)\nabla U(\vartheta),\qquad
 \ddot q=(1+\eta U(\vartheta))\sin q,\\
 \mathcal L&=\tfrac12(|\dot\vartheta|_B^2+\dot q^2)+W(q)(1+\eta U(\vartheta)),\\
 \mathcal E&=\tfrac12(|\dot\vartheta|_B^2+\dot q^2)-W(q)(1+\eta U(\vartheta))
             =H/\rho^2 .
 \end{aligned}
\end{equation}

Since \(J_{d-1}=\rho\dot\vartheta_{d-1}/\delta\), a change of \(K^{d-1}\) in velocity
changes this action by \(\rho K^{d-1}/\delta\).
Our choice of \(K\) uses \((d-1)\bk=1/2-a\) and
\[
 \frac{\sqrt\eps}{\delta}X^{(d-1)\bk}
 =\frac{\sqrt\eps}{\delta}
  \left(\frac{\delta^{(2n-1)/(n-1)}}{\eps}\right)^{1/2-a}
 =(\eps/\delta)^a,\qquad
 d\bk-\tfrac12=\frac1{2n(n-2)} .
\]
Put \(w=(K,K^2,\ldots,K^{d-1})\), \(S=|w|_{B_-}\).
For \(0<\eps\le d_A\delta^{(2n-1)(n-1)}\), we have \(X\ge1/d_A\).
Take \(d_A\) small enough that the quantity rounded up in \eqref{eq:parameters}
is at least one. Using \(\lceil x\rceil\le2x\) for \(x\ge1\) and
\(\sqrt{\eps/[2(1+e^s)]}\le\rho\le\sqrt\eps\), we obtain
\begin{equation}\label{eq:scaling}
 \begin{aligned}
 4A(\eps/\delta)^a&\le \rho K^{d-1}/\delta\le C_A(\eps/\delta)^a,\\
 K^{d-1}/\sqrt\delta&\le S\le 2K^{d-1}/\sqrt\delta,\qquad
 S/V\le C_A\frac{\sqrt\delta}{l_d}(\eps/\delta)^a,\\
 V/K^d&\le\rho^{-1}/K^d\le C_A\eps^{-1/2}X^{-d\bk}
 =C_A\left(\eps/\delta^{(2n-1)(n-1)}\right)^{1/[2n(n-2)]}.
 \end{aligned}
\end{equation}
In the second line, we used
\(K^{2d-2}/\delta\le S^2=\sum_{i=1}^{d-1}K^{2i}/l_i^2
\le\delta^{-1}\sum_{i=1}^{d-1}K^{2i}\le4K^{2d-2}/\delta\).
The last line uses \(\eps^{-1/2}X^{-d\bk}=\eps^{d\bk-1/2}\delta^{-p_n d\bk}\)
and \(p_n d\bk/(d\bk-1/2)=(2n-1)(n-1)\).
We need the last bound to construct the integer vectors in
Lemma~\ref{lem:digits}. Since \(\sqrt\delta\le l_d\) and \(\eps/\delta\le d_A\),
taking \(d_A\le1\) small makes \(K\) large and ensures
\[
 S/V\le C_A d_A^a\le1/4,\qquad
 \rho^{-1}/K^d\le C_A d_A^{1/[2n(n-2)]}\le1/2 .
\]
We prescribe a curve of velocities on the ellipsoid \(|v|_B=V\) by
\begin{equation}\label{eq:arc}
 \Gamma(z)=(zw,l_d\sqrt{V^2-z^2S^2}),\quad 1\le z\le2,\qquad
 |\Gamma|_B=V,\quad
 |\Gamma'|_B^2=S^2+\frac{z^2 S^4}{V^2-z^2 S^2}\le4S^2 .
\end{equation}
The change in \(\Gamma_{d-1}\) is \(K^{d-1}\).
We use the following \(d\) Fourier modes to prove the lower bound in \eqref{eq:gap}.

\begin{lemma}\label{lem:digits}
For each \(v=\Gamma(z)\), there is an integer matrix of determinant
\(\pm1\) whose \(d\) rows \(k_i\) satisfy
\(|k_i|_1+|k_i\cdot v|\le C K\).
\end{lemma}
\begin{proof}
Take \(e_1\) and the \(d-2\) rows \(K e_i-e_{i+1}\), \(1\le i<d-1\).
Their scalar products with \(v\) are \(zK\) and
\(z(K K^i-K^{i+1})=0\), respectively.
Since \(0<v_d\le l_d V\le K^d/2\), the nearest integer
\(r_0=\lfloor v_d/(zK)+1/2\rfloor\) lies in
\([0,(K^{d-1}+1)/2]\subset[0,K^{d-1})\).
This implies that \(d-1\) base-\(K\) digits suffice for \(r_0\).
Using these digits for the last row, we have
\[
 r_0=\sum_{i=1}^{d-1}r_iK^{i-1},\quad 0\le r_i<K,\qquad
 k_d=e_d-\sum_{i=1}^{d-1}r_i e_i,\quad
 |k_d\cdot v|=|v_d-zK r_0|\le zK/2 .
\]
Thus \(|k_d|_1\le1+(d-1)(K-1)\). The matrix is triangular
with diagonal entries \(1,-1,\ldots,-1,1\).
\end{proof}

\subsection{One pendulum passage}

Use real angles to count complete turns. For \(T\ge1\) and
\(\phi_\pm\in\R^d\), a \emph{passage} is an absolutely continuous path
\(z=(\vartheta,q)\) on \([0,T]\) with \(\int_0^T|\dot z|^2\,\dd u<\infty\)
and the following endpoints. Write \(v\) for the mean velocity of \(\vartheta\).
\[
 q(0)=-\pi,\quad q(T)=\pi,\qquad
 \vartheta(0)=\phi_-,\quad\vartheta(T)=\phi_+,\qquad
 v=(\phi_+-\phi_-)/T .
\]
Let \(\mathcal A(T,\phi_-,\phi_+)\) be the infimum of
\(\int_0^T\mathcal L\,\dd u\) over these paths. The bounds are uniform in \(v,B\).

\begin{lemma}\label{lem:passage}
A minimizer exists with \(\dot q>0\). Put
\(D_T(u)=\min(u,T-u)\) and \(Y=\vartheta-\phi_- -uv\).
For this minimizer,
\begin{equation}\label{eq:passagebounds}
 \begin{gathered}
 \dot q^2+W(q)\le C e^{-cD_T(u)},\qquad
 \sup_{[0,T]}(|Y|_B+|\dot Y|_B)\le C\eta,\qquad
 |\dot Y(T/2)|_B\le C\eta/T,\\
 \left|\mathcal E-\tfrac12|v|_B^2\right|
 \le C\big[(1+|v|_B)\eta/T+e^{-cT}\big].
 \end{gathered}
\end{equation}
\end{lemma}
\begin{proof}
Put \(\widehat B=\diag(B,1)\) and \(\mathcal V(z)=W(q)(1+\eta U(\vartheta))\).
Since \(|U|\le\sum_{k\ne0}c_k\le1\) and \(\eta\le1/2\),
\(\mathcal V\ge W/2\ge0\).
With \(\gamma(x)=z(Tx)\) for \(0\le x\le1\), the action becomes
\[
 \mathcal S(T,\gamma)=\int_0^1
 \left(\frac{|\gamma'|_{\widehat B}^2}{2T}+T\mathcal V(\gamma)\right)\dd x .
\]
The straight line has finite action. For use in Section~4.4, we allow the data
to vary. If \(T_j\to T\ge1\), the endpoints converge, and
\(\mathcal S(T_j,\gamma_j)\le C\), then \(\widehat B\ge\Id\) leads to
\[
 \|\gamma_j'\|_2^2\le 2CT_j,\qquad
 |\gamma_j(x)-\gamma_j(y)|\le\|\gamma_j'\|_2 |x-y|^{1/2}.
\]
By Arzel\`a--Ascoli and weak compactness in \(L^2\), we can pass to a subsequence on which
\(\gamma_j\to\gamma\) uniformly and \(\gamma_j'\rightharpoonup w\) in \(L^2\).
Testing the weak convergence against the indicator of \([0,x]\), we find
\(\gamma(x)=\gamma(0)+\int_0^x w\,\dd y\), hence \(\gamma'=w\).
The potentials converge uniformly. By expanding the kinetic energy, we obtain
\[
 \mathcal S(T_j,\gamma_j)=\mathcal S(T,\gamma)
 +\frac1{2T_j}\int_0^1|\gamma_j'-\gamma'|_{\widehat B}^2\,\dd x+o(1),
 \qquad
 \int_0^1\langle\gamma_j'-\gamma',\gamma'\rangle_{\widehat B}\,\dd x\to0 .
\]
In particular, \(\mathcal S(T,\gamma)\le\liminf_j\mathcal S(T_j,\gamma_j)\).
For \(T_j=T\) and fixed endpoints, start with a minimizing sequence.
Its limit along the chosen subsequence attains the infimum.

Replace \(q\) by \(\mathcal P(q)=2\arcsin(\sin(q/2))\in[-\pi,\pi]\).
This continuous piecewise linear function has slopes \(\pm1\), so
\[
 |\mathcal P(x)-\mathcal P(y)|\le|x-y|,\qquad
 |(\mathcal P\circ q)'|\le|\dot q|\ \text{a.e.},\qquad
 W(\mathcal P(q))=2\sin^2(q/2)=W(q).
\]
As \(\mathcal P(\pm\pi)=\pm\pi\), the new path still minimizes the action
among all passages.

For any absolutely continuous variation \(h\) with square-integrable
derivative and \(h(0)=h(T)=0\), the first variation yields
\[
 0=\int_0^T(\widehat B\dot z\cdot\dot h+\nabla\mathcal V(z)\cdot h)\,\dd u
 =\int_0^T b\cdot\dot h\,\dd u,\qquad
 b(u)=\widehat B\dot z(u)-\int_0^u\nabla\mathcal V(z(x))\,\dd x .
\]
By taking \(\dot h=b-\bar b\), where \(\bar b=T^{-1}\int_0^T b\,\dd u\),
we have \(\int_0^T|b-\bar b|^2\,\dd u=0\).
Thus \(\widehat B\dot z=\bar b+\int_0^u\nabla\mathcal V(z(x))\,\dd x\),
so \(z\in C^2\) and \(\widehat B\ddot z=\nabla\mathcal V(z)\).

At an interior contact with \(\pm\pi\), we would have \(\dot q=0\).
For \(q_*\in\{0,\pm\pi\}\), initial data \((q_*,0)\) force
\(q\equiv q_*\) by uniqueness in \eqref{eq:lagrangian}. Hence, at the
first zero \(u_0\), we have \(d_0=\dot q(u_0)>0\). Since
\[
 \dot q(u)=d_0+\int_{u_0}^u(1+\eta U(\vartheta(x)))\sin q(x)\,\dd x ,
\]
we get \(\dot q\ge d_0\) to the left of \(u_0\) and, as long as \(q\ge0\), to its
right. Thus there is no second zero, and \(\dot q>0\) throughout.

Let \(u(x)\) be the time when \(q=x\).
By multiplying the equation for \(q\) by \(2\dot q\) and integrating from \(u_0\), we obtain
\begin{equation}\label{eq:pendulum}
 2(1-\eta)W(q)\le
 \dot q^2-d_0^2=2\int_0^q(1+\eta U(\vartheta(u(x))))\sin x\,\dd x
 \le 2(1+\eta)W(q).
\end{equation}
Since \(W(q)=2\sin^2(q/2)\ge2q^2/\pi^2\) and \(2(1-\eta)\ge1\), we have
\[
 T=\int_{-\pi}^{\pi}\frac{\dd x}{\dot q(u(x))}
 \le\int_{-\pi}^{\pi}\frac{\dd x}{\sqrt{d_0^2+c^2x^2}}
 =\frac2c\arsinh(c\pi/d_0),\qquad d_0\le\frac{c\pi}{\sinh(cT/2)}.
\]
On either side of \(u_0\), we have \(\dot q\ge c|q|\). Thus
\[
 (e^{cu}q)'\ge0\quad(u\le u_0),\qquad
 (e^{-cu}q)'\ge0\quad(u\ge u_0)
 \quad\Longrightarrow\quad |q(u)|\le\pi e^{-cD_T(u)} .
\]
Now \(\dot q^2+W(q)\le d_0^2+4W(q)\le d_0^2+2q^2\)
proves the first estimate in \eqref{eq:passagebounds}.

Since \(\norm{B^{-1/2}}\le1\) and \(\norm{\nabla U}_\infty\le\sum_{k\ne0}|k|_1 c_k<\infty\),
it follows from the equation for \(Y\) that
\[
 \ddot Y=g:=\eta W(q)B^{-1}\nabla U,\qquad
 |g|_B=\eta W(q)|B^{-1/2}\nabla U|\le C\eta e^{-cD_T}.
\]
From \(0=Y(T)-Y(0)=T\dot Y(0)+\int_0^T(T-x)g(x)\,\dd x\), we get
\begin{align*}
 Y(u)&=-\int_0^T\frac{\min(u,x)(T-\max(u,x))}{T}g(x)\,\dd x,\\
 \dot Y(u)&=\int_0^u\frac{x}{T}g(x)\,\dd x
             -\int_u^T\left(1-\frac xT\right)g(x)\,\dd x .
\end{align*}
The first kernel is bounded by \(D_T(x)\). The second has modulus
at most one, and at \(u=T/2\), it has modulus \(D_T(x)/T\). Hence
\[
 \sup_u(|Y(u)|_B+|\dot Y(u)|_B)+T|\dot Y(T/2)|_B
 \le C\eta\int_0^T(1+D_T)e^{-cD_T}\,\dd u
 \le 2C\eta\int_0^\infty(1+x)e^{-cx}\,\dd x .
\]
The energy identity at \(T/2\) implies
\[
 \left|\mathcal E-\tfrac12|v|_B^2\right|
 \le |v|_B|\dot Y|_B+\tfrac12|\dot Y|_B^2
       +\tfrac12\dot q^2+2W(q)
 \le C\big[(1+|v|_B)\eta/T+e^{-c'T}\big] .
\]
\end{proof}

\subsection{Dependence on the phase}

The phases \(\phi_-,\phi_+\) are the endpoint values of \(\vartheta\).
Let \(S_0(T)\) be the least action of \(\dot q^2/2+W(q)\) with
\(q(0)=-\pi,\ q(T)=\pi\). Write \(\sech x=1/\cosh x\) and set
\[
 M_\pm(v,\phi)=\int_0^\infty2\sech^2 x\,U(\phi\pm xv)\,\dd x,\qquad
 M(v,\phi)=M_+(v,\phi)+M_-(v,\phi).
\]
At a common endpoint \(\phi\), the preceding and following passages
contribute \(M_-(v_-,\phi)\) and \(M_+(v_+,\phi)\), respectively,
where \(v_\pm\) are their mean velocities.

\begin{lemma}\label{lem:phase}
For \(1\le l\le T/2\), uniformly in \(v,\phi_\pm,B\),
\begin{equation}\label{eq:expansion}
 \begin{aligned}
 &\left|\mathcal A(T,\phi_-,\phi_+)-\tfrac12 T|v|_B^2-S_0(T)
        -\eta\big[M_+(v,\phi_-)+M_-(v,\phi_+)\big]\right|\\
 &\hspace{5em}\le C\eta\big[e^{Cl}(\eta+e^{-cT})+e^{-cl}\big].
 \end{aligned}
\end{equation}
\end{lemma}
\begin{proof}
At the left endpoint, we compare \(q\) with
\(q_-(u)=-4\arctan(e^{-u})\). Direct differentiation shows that
\[
 q_-(0)=-\pi,\quad \dot q_-=2\sech u,\quad
 \ddot q_-=\sin q_-,\quad W(q_-)=2\sech^2u .
\]
By \eqref{eq:pendulum},
\(|\dot q(0)-2|\le(d_0^2+4\eta)/2\le C(\eta+e^{-cT})\).
For \(b=q-q_-\), \(|\ddot b|\le|\sin q-\sin q_-|+\eta\le|b|+\eta\).
Integrating for \(0\le u\le l\) and applying Gronwall's inequality, we obtain
\[
 |b(u)|+|\dot b(u)|
 \le C(\eta+e^{-cT})+\int_0^u(|b|+|\dot b|+\eta)\,\dd x
 \le Ce^{Cl}(\eta+e^{-cT}).
\]
The reflected function \(q_+(u)=-q(T-u)\) satisfies
\(\ddot q_+=(1+\eta U(\vartheta(T-u)))\sin q_+\) with
\(q_+(0)=-\pi\) and \(|\dot q_+(0)-2|\le C(\eta+e^{-cT})\).
Thus the same bound holds for \(q_+-q_-\).
Write \(\mathcal B=\int_0^T W(q)U(\vartheta)\,\dd u\) and
\(M_*=M_+(v,\phi_-)+M_-(v,\phi_+)\).
The two end intervals can be treated together since
\(\phi_-+(T-u)v=\phi_+-uv\) and \(W(-q)=W(q)\). We obtain
\begin{align*}
 |\mathcal B-M_*|&\le \norm{\nabla U}_\infty\sup|Y|\int_0^T W(q)\,\dd u\\
 &\quad+\int_0^l\big(|q(u)-q_-(u)|+|q_+(u)-q_-(u)|\big)\,\dd u\\
 &\quad+C\int_l^{T-l}e^{-cD_T(u)}\,\dd u+4\int_l^\infty\sech^2u\,\dd u\\
 &\le C\eta+Cl e^{Cl}(\eta+e^{-cT})+C'e^{-c'l}.
\end{align*}
The first line uses \(\vartheta=\phi_-+uv+Y\), and the second uses
\(|W'|\le1\). The last two integrals bound the contribution from the middle
of the passage and the omitted tails. For the integral \(\mathcal B_0\) along the uncoupled
minimizer, we set \(\eta=0\) and \(Y=0\) in the same estimate to obtain
\(|\mathcal B_0-M_*|\le Cl e^{Cl-cT}+C'e^{-c'l}\).

Since \(\int_0^T\dot Y\,\dd u=0\),
\(\int_0^T|\dot\vartheta|_B^2\,\dd u=T|v|_B^2+\int_0^T|\dot Y|_B^2\,\dd u\).
The definition of \(S_0(T)\) yields the lower bound below.
Testing the action on the uncoupled minimizer leads to the upper bound.
\[
 \eta(\mathcal B-M_*)\le
 \mathcal A-\tfrac12T|v|_B^2-S_0(T)-\eta M_*\le\eta(\mathcal B_0-M_*).
\]
As \(l\le e^l\), increasing \(C\) in the exponential proves \eqref{eq:expansion}.
\end{proof}

For \(v\) on the curve \eqref{eq:arc}, we now compare the phase
\(\phi=0\) with points on a small sphere around it. By inserting
\eqref{eq:potential} and adding the two cosines, we obtain
\begin{align*}
 M(v,\phi)&=-\sum_{k\ne0}c_k\mathcal K(k\cdot v)\cos(k\cdot\phi),\\
 \mathcal K(y)&=4\int_0^\infty\sech^2 x\cos(yx)\,\dd x
 =\frac{2\pi y}{\sinh(\pi y/2)}\ge4e^{-\pi|y|/2}\quad(y\ne0),
 \qquad \mathcal K(0)=4 .
\end{align*}
The sum and integral can be interchanged since
\(\sum c_k\le1\) and \(\int_0^\infty\sech^2 x\,\dd x=1\).
For \(y>0\), integrate \(f(z)=e^{iyz}/\cosh^2z\) around the rectangle
with vertices \(\pm R,\pm R+i\pi\). Since \(f(z+i\pi)=e^{-\pi y}f(z)\)
and \(|f(\pm R+it)|\le1/\sinh^2 R\) for \(0\le t\le\pi\),
\[
 f(i\pi/2+w)=-e^{-\pi y/2}\left(w^{-2}+iyw^{-1}+O(1)\right),\qquad
 (1-e^{-\pi y})\frac{\mathcal K(y)}2
 =2\pi i(-iy)e^{-\pi y/2}.
\]
Here we used \(\cosh(i\pi/2+w)=i\sinh w\) and the residue theorem
as \(R\to\infty\). The stated bound follows from evenness and
\(\sinh x\le xe^x\) for \(x\ge0\).

Let \(C_v\) have the rows from Lemma~\ref{lem:digits}.
Since \(|\det C_v|=1\), each entry of \(C_v^{-1}\) is, up to sign,
a determinant of size \(d-1\), bounded by \((d-1)!(CK)^{d-1}\).
Thus \(|p|\le\norm{C_v^{-1}}|C_vp|\le C'K^{d-1}|C_vp|\).
Choose \(a_0>0\) so that \(|k_i\cdot p|\le CK|p|\le\pi/2\)
for \(|p|\le\sigma:=a_0/K\).
By Lemma~\ref{lem:digits} and the formula for \(\mathcal K\),
\(c_{k_i}\mathcal K(k_i\cdot v)\ge c\exp[-(s+1)|k_i|_1-\pi|k_i\cdot v|/2]
\ge c e^{-CK}\).
All terms of \(M(v,p)-M(v,0)\) are nonnegative, so we retain only
these \(d\) terms for a lower bound. Using \(1-\cos x\ge2x^2/\pi^2\)
for \(|x|\le\pi\), we find that on the sphere \(|p|=\sigma\),
\begin{equation}\label{eq:gap}
 \begin{aligned}
 M(v,p)-M(v,0)
 &\ge\sum_{i=1}^d c_{k_i}\mathcal K(k_i\cdot v)(1-\cos(k_i\cdot p))\\
 &\ge c e^{-CK}|C_v p|^2\ge c'e^{-CK}K^{-2d}
 \ge g_K:=c_7 e^{-C_7K}.
 \end{aligned}
\end{equation}
Here \(K^{-2d}\ge e^{-K}\) for large \(K\).
Take \(l=B_2K\) in \eqref{eq:expansion}, first choosing \(cB_2>C_7+1\)
and then \(B_1>CB_2+C_7+2\). For
\(T\ge\eta^{-2}/2=e^{2B_1K}/2\) and large \(K\),
\(l\le T/2\) and \(e^{-cT}\le\eta\).
Since \(e^{CB_2K}\eta+e^{-cB_2K}\le2e^{-(C_7+1)K}\) and \(V\le K^d/2\),
\begin{equation}\label{eq:smallerror}
 C\big[e^{CB_2K}(\eta+e^{-cT})+e^{-cB_2K}\big]\le g_K/16,\qquad
 V^2\eta\le K^{2d}e^{-B_1 K}=o(g_K).
\end{equation}
The constants in \eqref{eq:expansion} and \eqref{eq:gap} are independent
of \(B_1,B_2\), so these choices are consistent.

\subsection{Joining the passages}

We choose the endpoints and durations together. Set
\(\bar T=\eta^{-2}\), \(N=1+\lceil\bar T\rceil\) and
\(v_i=\Gamma(1+i/(N-1))\) for \(0\le i<N\).
Starting with \(\phi_0^0=0\), round each component of
\(\phi_i^0+\bar T v_i\) to the nearest multiple of \(2\pi\). Then
\(\phi_{i+1}^0\in2\pi\Z^d\) and
\(|\phi_{i+1}^0-\phi_i^0-\bar T v_i|\le\pi\sqrt d\).
We fix \(\phi_0=\phi_0^0,\ \phi_N=\phi_N^0\) and allow
\(|\phi_i-\phi_i^0|\le\sigma\) for \(1\le i<N\).
The durations \(T_i\in[\bar T-1,\bar T+1]\), \(0\le i<N\), vary
independently. We minimize
\begin{equation}\label{eq:chain}
 \mathcal C=\sum_{i=0}^{N-1}
 \left[\mathcal A(T_i,\phi_i,\phi_{i+1})+\tfrac12 V^2T_i\right].
\end{equation}
For a minimizing sequence, take \(T_{i,j}\to T_i\) and
\(\phi_{i,j}\to\phi_i\) along a subsequence in the compact parameter set.
Choose minimizing paths \(\gamma_{i,j}\) on \([0,1]\). Since every term in
\eqref{eq:chain} is nonnegative and the sums are bounded, we can apply
the argument of Lemma~\ref{lem:passage} to extract a common subsequence
along which \(\gamma_{i,j}\to\gamma_i\) uniformly for all \(i\). Thus
\[
 \mathcal C\le\sum_i\big[\mathcal S(T_i,\gamma_i)+V^2T_i/2\big]
 \le\liminf_j\sum_i\big[\mathcal S(T_{i,j},\gamma_{i,j})+V^2T_{i,j}/2\big]
 =\inf\mathcal C .
\]
We can therefore take a minimizer with \(\dot q>0\) on every passage.

Put \(w_i=(\phi_{i+1}-\phi_i)/T_i\) and \(D_i=|\phi_{i+1}-\phi_i|_B\).
The rounding error in the \(B\)-norm is at most \(\pi\sqrt{d/\delta}\).
Indeed, \(|x|_B\le|x|/\sqrt\delta\), and
\(\delta^{-1/2}/V=\rho/(l_d\sqrt\delta)\le\sqrt\eps/\delta\le\sqrt{d_A}\).
Taking \(d_A\) smaller if necessary, we get from \eqref{eq:arc}
\begin{equation}\label{eq:joiningerrors}
 \begin{aligned}
 |D_i-V\bar T|&\le(2\sigma+\pi\sqrt d)/\sqrt\delta\le V/2,\\
 |w_i-v_i|_B&\le\big[(2\sigma+\pi\sqrt d)/\sqrt\delta
                      +V|T_i-\bar T|\big]/T_i\le C V\eta^2,\\
 |w_i-w_{i-1}|_B&\le 2CV\eta^2+2S/(N-1)\le C'V\eta^2
 \qquad(1\le i<N).
 \end{aligned}
\end{equation}

\step{Varying an endpoint}
Suppose \(|\phi_i-\phi_i^0|=\sigma\) for some \(1\le i<N\).
At fixed durations, move \(\phi_i\) to \(\phi_i^0\). Write \(\mathcal C'\)
for the new value of \eqref{eq:chain}. With \(p=\phi_i^0-\phi_i\), the
new velocities are \(w'_{i-1}=w_{i-1}+p/T_{i-1}\) and \(w'_i=w_i-p/T_i\).
The change in the kinetic terms of \eqref{eq:expansion} is
\[
 \sum_{j=i-1}^i\tfrac{T_j}2(|w'_j|_B^2-|w_j|_B^2)
 =\langle w_{i-1}-w_i,p\rangle_B+
 \tfrac12(T_{i-1}^{-1}+T_i^{-1})|p|_B^2\le CV^2\eta^2,
\]
by \eqref{eq:joiningerrors}, \(|p|_B\le\sigma/\sqrt\delta\le CV\) and
\(T_j^{-1}\le2\eta^2\). In all four uses of \eqref{eq:expansion},
we may replace the velocities in \(M_\pm\) by \(v_i\), since
\[
 \norm{\partial_v M_\pm}\le\norm{\nabla U}_\infty
 \int_0^\infty2x\sech^2 x\,\dd x,\qquad
 \max_{j=i-1,i}\big(|w_j-v_i|+|w'_j-v_i|\big)\le CV\eta^2 .
\]
The total error is at most \(CV\eta^3\). The two outer phases and the
durations are unchanged. At the common endpoint, periodicity and
\(\phi_i^0\in2\pi\Z^d\) imply \(M(v_i,\phi_i)=M(v_i,-p)\) and
\(M(v_i,\phi_i^0)=M(v_i,0)\). Thus \eqref{eq:gap} and \eqref{eq:smallerror} yield
\begin{align*}
 \mathcal C'-\mathcal C
 &\le CV^2\eta^2+\eta[M(v_i,0)-M(v_i,-p)]+4\eta g_K/16+CV\eta^3\\
 &\le C'V^2\eta^2-3\eta g_K/4<0 .
\end{align*}
This contradicts minimality, so \(|\phi_i-\phi_i^0|<\sigma\).

\step{Varying a duration}
Let \(\mathcal E_i\) be the energy on passage \(i\).
By \(|w_i|_B=D_i/T_i\le2V\), \(V=l_d/\rho\ge\sqrt{\delta/\eps}\ge1\)
and \eqref{eq:passagebounds},
\begin{equation}\label{eq:energy}
 \begin{aligned}
 \mathcal E_i-\tfrac12V^2
 &=\frac{(D_i-VT_i)(D_i/T_i+V)}{2T_i}
    +\mathcal E_i-\tfrac12|w_i|_B^2,\\
 T_i\left|\mathcal E_i-\tfrac12|w_i|_B^2\right|
 &\le C\big[(1+V)\eta+T_i e^{-cT_i}\big]<V^2/8
 \end{aligned}
\end{equation}
for large \(K\). If \(T_i=\bar T\pm1\), then \eqref{eq:joiningerrors}
implies \(\pm(D_i-VT_i)=\pm(D_i-V\bar T)-V\le -V/2\), so
\[
 \pm T_i(\mathcal E_i-V^2/2)
 \le -\tfrac V4(D_i/T_i+V)+V^2/8\le -V^2/8 .
\]
Fix the minimizing path \(\gamma_i\) on \([0,1]\) and vary its duration.
Then \(\mathcal J_i(T)=\mathcal S(T,\gamma_i)+V^2T/2\)
is minimal at \(T_i\) since
\[
 \mathcal J_i(T)-\mathcal J_i(T_i)\ge
 \mathcal A(T,\phi_i,\phi_{i+1})-\mathcal A(T_i,\phi_i,\phi_{i+1})
 +\tfrac12 V^2(T-T_i)\ge0 .
\]
By conservation of energy on this passage,
\[
 \mathcal J_i'(T_i)=\frac{V^2}2-\int_0^1\left(
 \frac{|\gamma_i'|_{\widehat B}^2}{2T_i^2}-\mathcal V(\gamma_i)
 \right)\dd x=\frac{V^2}2-\mathcal E_i .
\]
At \(T_i=\bar T\pm1\), we would have \(\pm\mathcal J_i'(T_i)\ge V^2/(8T_i)>0\),
so a move into the interval would decrease \(\mathcal J_i\).
Hence \(|T_i-\bar T|<1\) and \(\mathcal J_i'(T_i)=0\), leading to
\(\mathcal E_i=V^2/2\) for all \(i\).

\step{Matching velocities}
For \(1\le i<N\), vary \(\phi_i\) by \(\tau p\), \(p\in\R^d\).
On the adjacent passages, set \(\vartheta_j^\tau=\vartheta_j+\tau\xi_j\)
with \(\xi_{i-1}(u)=up/T_{i-1}\), \(\xi_i(u)=(1-u/T_i)p\).
For either sign of small \(\tau\), these paths are admissible.
Let \(\mathcal H(\tau)\) be the sum of their two action integrals. Then
\(\mathcal H(\tau)\ge\sum_{j=i-1}^i\mathcal A(T_j,\phi_j^\tau,\phi_{j+1}^\tau)\ge \mathcal H(0)\),
where \(\phi_i^\tau=\phi_i+\tau p\) and \(\phi_j^\tau=\phi_j\) for \(j\ne i\).
By integration by parts and \eqref{eq:lagrangian},
\begin{align*}
 0=\mathcal H'(0)&=\sum_{j=i-1}^i\int_0^{T_j}
 \big(\langle\dot\vartheta_j,\dot\xi_j\rangle_B
      +\eta W(q_j)\nabla U(\vartheta_j)\cdot\xi_j\big)\,\dd u\\
 &=\sum_{j=i-1}^i[\langle\dot\vartheta_j,\xi_j\rangle_B]_0^{T_j}
 =\langle\dot\vartheta_{i-1}(T_{i-1})-\dot\vartheta_i(0),p\rangle_B .
\end{align*}
Thus the rotator velocities coincide. As \(W(\pi)=W(-\pi)\),
\[
 \tfrac12\big(\dot q_{i-1}(T_{i-1})^2-\dot q_i(0)^2\big)
 =\mathcal E_{i-1}-\mathcal E_i=0 .
\]
Both velocities are positive by Lemma~\ref{lem:passage}. With
\(Q_j=q_j+2\pi j\), we have \(Q_{j-1}(T_{j-1})=\pi+2\pi(j-1)
=-\pi+2\pi j=Q_j(0)\). Thus the positions and velocities agree.
By uniqueness, the pieces form a classical orbit of \eqref{eq:lagrangian}.

\subsection{Physical time and displacement}

By \eqref{eq:passagebounds} and \eqref{eq:joiningerrors}, on passage \(i\) we have
\[
 |\dot\vartheta-v_i|_B\le|\dot\vartheta-w_i|_B+|w_i-v_i|_B
 \le C(\eta+V\eta^2)\le C'\eta,\qquad
 |B(\dot\vartheta-v_i)|\le C'\eta/\sqrt\delta .
\]
Here \(V\eta\le1\) by \eqref{eq:smallerror} and
\(\norm{B^{1/2}}\le\delta^{-1/2}\).
Also, \(\dot q^2\le d_0^2+4(1+\eta)\le9\) by \eqref{eq:pendulum}.
At the reference velocity \(\Gamma(z)\), the last rotator has action
\[
 \rho l_d^{-2}\Gamma_d(z)=\sqrt{1-z^2S^2/V^2},\qquad
 0\le1-\sqrt{1-z^2S^2/V^2}\le 4 S^2/V^2 .
\]
Since \(\norm{B_-}\le\delta^{-1}\) and \(|w|\le2K^{d-1}\),
\eqref{eq:lagrangian} and \eqref{eq:scaling} yield
\begin{align*}
 |J-e_d|&\le\rho|B(\dot\vartheta-v_i)|+2\rho\norm{B_-}|w|+4S^2/V^2\\
 &\le C_A\big[\eta\sqrt{\eps/\delta}+(\eps/\delta)^a+(\eps/\delta)^{2a}\big].
\end{align*}
Thus \(|I-e_{n-1}|\le|J-e_d|+3\rho\le C'_A d_A^a\le1/4\)
after decreasing \(d_A\).
Since \((v_{N-1}-v_0)_{d-1}=K^{d-1}\) and
\(|(\dot\vartheta-v_i)_{d-1}|\le\sqrt\delta\,|\dot\vartheta-v_i|_B\),
at the final physical time \(t_\eps=\rho^{-1}\sum_iT_i\), we have
\begin{align*}
 |\Delta I_{n-2}(t_\eps)|
 &\ge\frac{\rho}{\delta}\big(K^{d-1}-2C'\eta\sqrt\delta\big)
 \ge\frac{\rho K^{d-1}}{2\delta}\ge2A(\eps/\delta)^a,\\
 t_\eps&\le 2\rho^{-1}N\eta^{-2}\le 3K^d e^{4 B_1K},\\
 \log(1+t_\eps)&\le \log4+d\log K+4B_1K
 \le CK\le C_A(\delta^{p_n}/\eps)^{\bk}.
\end{align*}
Here \(N\le3\eta^{-2}\) and \(\rho^{-1}\le K^d/2\) by \eqref{eq:scaling}.
This proves \eqref{eq:multiupper} and completes the proofs of
Theorems~\ref{thm:positive}--\ref{thm:multi}.\hfill\(\square\)


\begingroup
\small
\begin{thebibliography}{99}
\setlength{\itemsep}{1.4pt plus .3pt}
\setlength{\parsep}{0pt}
\setlength{\parskip}{0pt}
\bibitem{arnold1963}
V.~I. Arnol'd,
\doi{10.1070/RM1963v018n05ABEH004130}{Proof of a theorem of A.~N. Kolmogorov on the invariance of quasi-periodic motions under small perturbations of the Hamiltonian},
\emph{Russian Math. Surveys} \textbf{18} (1963), no.~5, 9--36.

\bibitem{barbieri2025}
S. Barbieri,
\doi{10.1016/j.aim.2025.110643}{Semi-algebraic geometry and generic Hamiltonian stability},
\emph{Adv. Math.} \textbf{482} (2025), 110643.

\bibitem{bmm2022}
S. Barbieri, J.-P. Marco and J.~E. Massetti,
\doi{10.1007/s00220-022-04464-0}{Analytic smoothing and Nekhoroshev estimates for H\"older steep Hamiltonians},
\emph{Comm. Math. Phys.} \textbf{396} (2022), 349--381.

\bibitem{bes1996}
U. Bessi,
\doi{10.1016/0362-546X(94)00270-R}{An approach to Arnold's diffusion through the calculus of variations},
\emph{Nonlinear Anal.} \textbf{26} (1996), 1115--1135.

\bibitem{bes1997}
U. Bessi,
\doi{10.1088/0951-7715/10/3/010}{Arnold's example with three rotators},
\emph{Nonlinearity} \textbf{10} (1997), 763--781.

\bibitem{bf2021}
A. Bounemoura and J. F\'ejoz,
\doi{10.1090/memo/1319}{Hamiltonian perturbation theory for ultra-differentiable functions},
\emph{Mem. Amer. Math. Soc.} \textbf{270} (2021), no.~1319, 1--89.

\bibitem{bm2011}
A. Bounemoura and J.-P. Marco,
\doi{10.1088/0951-7715/24/1/005}{Improved exponential stability for near-integrable quasi-convex Hamiltonians},
\emph{Nonlinearity} \textbf{24} (2011), 97--112.

\bibitem{cdg2026}
A. Celletti, A. Dogkas and A.~F. Guido,
\doi{10.1088/1361-6544/ae6c89}{Effective stability estimates close to resonances with applications to rotational dynamics},
\emph{Nonlinearity} \textbf{39} (2026), 055015.

\bibitem{guzzo1999}
M. Guzzo,
\doi{10.1070/RD1999v004n02ABEH000104}{Nekhoroshev stability of quasi-integrable degenerate Hamiltonian systems},
\emph{Regul. Chaotic Dyn.} \textbf{4} (1999), no.~2, 78--102.

\bibitem{gcb2014}
M. Guzzo, L. Chierchia and G. Benettin,
\doi{10.4171/RLM/679}{The steep Nekhoroshev's theorem and optimal stability exponents (an announcement)},
\emph{Rend. Lincei Mat. Appl.} \textbf{25} (2014), 293--299.

\bibitem{gcb2016}
M. Guzzo, L. Chierchia and G. Benettin,
\doi{10.1007/s00220-015-2555-x}{The steep Nekhoroshev's theorem},
\emph{Comm. Math. Phys.} \textbf{342} (2016), 569--601.

\bibitem{hly2010}
Y. Han, Y. Li and Y. Yi,
\doi{10.1007/s00023-010-0026-7}{Invariant tori in Hamiltonian systems with high order proper degeneracy},
\emph{Ann. Henri Poincar\'e} \textbf{10} (2010), 1419--1436.

\bibitem{lm2005}
P. Lochak and J.-P. Marco,
\doi{10.2478/BF02475913}{Diffusion times and stability exponents for nearly integrable analytic systems},
\emph{Cent. Eur. J. Math.} \textbf{3} (2005), 342--397.

\bibitem{ln1992}
P. Lochak and A.~I. Neishtadt,
\doi{10.1063/1.165891}{Estimates of stability time for nearly integrable systems with a quasiconvex Hamiltonian},
\emph{Chaos} \textbf{2} (1992), 495--499.

\bibitem{ms2002}
J.-P. Marco and D. Sauzin,
\doi{10.1007/s10240-003-0011-5}{Stability and instability for Gevrey quasi-convex near-integrable Hamiltonian systems},
\emph{Publ. Math. Inst. Hautes \'Etudes Sci.} \textbf{96} (2003), 199--275.

\bibitem{nek1977}
N.~N. Nekhoroshev,
\doi{10.1070/RM1977v032n06ABEH003859}{An exponential estimate of the time of stability of nearly-integrable Hamiltonian systems},
\emph{Russian Math. Surveys} \textbf{32} (1977), no.~6, 1--65.

\bibitem{poschel}
J. P\"oschel,
\doi{10.1007/BF03025718}{Nekhoroshev estimates for quasi-convex Hamiltonian systems},
\emph{Math. Z.} \textbf{213} (1993), 187--216.

\bibitem{qian2019}
W. Qian, Y. Li and X. Yang,
\doi{10.1016/j.jde.2018.07.039}{Multiscale KAM theorem for Hamiltonian systems},
\emph{J. Differential Equations} \textbf{266} (2019), 70--86.

\bibitem{yuli2025}
B. Yu and Y. Li,
\doi{10.1016/j.jde.2025.113709}{Nekhoroshev stability for random generalized Hamiltonian systems with different regularities},
\emph{J. Differential Equations} \textbf{448} (2025), 113709.

\bibitem{zz2017}
J. Zhang and K. Zhang,
\doi{10.1088/1361-6544/aa72b7}{Improved stability for analytic quasi-convex nearly integrable systems and optimal speed of Arnold diffusion},
\emph{Nonlinearity} \textbf{30} (2017), 2918--2929.

\bibitem{kzhang2011}
K. Zhang,
\doi{10.1007/s00222-011-0319-6}{Speed of Arnold diffusion for analytic Hamiltonian systems},
\emph{Invent. Math.} \textbf{186} (2011), 255--290.

\bibitem{zhao2023}
X. Zhao and Y. Li,
\doi{10.1007/s10884-022-10179-6}{KAM in generalized Hamiltonian systems with multi-scales},
\emph{J. Dynam. Differential Equations} \textbf{35} (2023), 2971--2995.
\end{thebibliography}
\endgroup
\end{document}